\documentclass{article}
\usepackage[utf8]{inputenc}
\usepackage[english]{babel}
\usepackage{amsmath,amssymb,amsfonts,mathrsfs,mathtools}
\usepackage{amsthm}
\usepackage{setspace}
\usepackage{amsfonts}
\usepackage{subcaption}
\usepackage[T1]{fontenc}
\usepackage{pdfpages}
\usepackage{enumitem}

\usepackage{graphicx} 
\usepackage{tikz}

\usepackage{amsmath}
\usepackage{amsfonts}
\usepackage{amssymb}
\usepackage{amsthm}
\usepackage{setspace}
\usepackage{hyperref}
\usepackage{graphicx}
\usepackage{stmaryrd}
\usepackage{mathtools}
\usepackage{subcaption}
\usepackage{tikz}
\usepackage[T1]{fontenc}
\usepackage{xcolor}
\usepackage{float}
\usepackage{tikz-cd}
\usepackage[noadjust]{cite}
\usepackage{cite}
\usepackage{ragged2e}
\usepackage{geometry}
\usepackage{fancyhdr}
\usepackage{lineno}

\usepackage{stackengine}

\usepackage{amssymb}
\usepackage{mathtools} 
\usepackage{float}

\usepackage{authblk}
\usepackage{amsthm}
\usepackage{amsmath}
\usepackage{dsfont}

\theoremstyle{plain}
\newtheorem{theorem}{Theorem}[section]
\newtheorem{proposition}[theorem]{Proposition}
\newtheorem{lemma}[theorem]{Lemma}
\newtheorem{corollary}[theorem]{Corollary}
\newtheorem*{proposition8.2.2}{Proposition 8.2.2}

\theoremstyle{definition}
\newtheorem{definition}[theorem]{Definition}
\newtheorem{example}[theorem]{Example}
\newtheorem{remark}[theorem]{Remark}

\newtheorem{claim}[theorem]{Claim}

\newenvironment{claimproof}{\begin{proof}}{\end{proof}}

\newcommand{\Aut}{\mathrm{Aut}}
\newcommand{\Out}{\mathrm{Out}}
\newcommand{\Outc}{\mathrm{Out}_c}

\newcommand{\OutD}{\mathrm{Out}^{\mathcal{D}}}

\newcommand{\Stab}[2]{\operatorname{Stab}_{#1}\left(#2\right)}

\newcommand{\cd}{\mathrm{CD}}
\newcommand{\vcd}{\mathrm{VCD}}

\title{The cohomological dimension and subgroups of outer automorphism groups of large-type Artin groups}
\author{Oli Jones \footnote{Email: oli.jones@bristol.ac.uk Address: Fry Building School of Mathematics, University of Bristol, Woodland Road, Bristol, UK}}
\date{}

\begin{document}

\maketitle

\begin{abstract}
    Let $A_\Gamma$ be a large-type, chunk-rigid (e.g. triangle-free), one-ended Artin group. We give an explicit formula in terms of the defining graph $\Gamma$ for the virtual cohomological dimension of $\Out(A_\Gamma)$. Furthermore, we show that the virtual cohomological dimension is realised by a free abelian subgroup of $\Out(A_\Gamma)$ generated by Dehn twists with respect to a natural visual splitting of $A_\Gamma$. Along the way, we provide a simple characterisation in terms of $\Gamma$ for when $\Out(A_\Gamma)$ is virtually abelian; when it is not, we show that $\Out(A_\Gamma)$ contains a non-abelian free subgroup. We prove a weaker version of this dichotomy for subgroups of $\Out(A_\Gamma)$, showing that they are either virtually solvable, or contain a non-abelian free subgroup. 
\end{abstract}

\section{Introduction}

Given a finite simplicial graph $\Gamma$ such that each edge $\{a,b\}$ has a label $m_{ab} \in \mathbb{Z}$, we can define the \emph{Artin group} $A_\Gamma$ to be the group given by the presentation, $$\langle V(\Gamma) \ | \ \Pi(a,b,m_{ab}) = \Pi(b,a,m_{ab}), \forall \{a,b\} \in E(\Gamma) \rangle,$$ where  $\Pi(s,t,n)$ denotes the word $\underbrace{sts\cdots}_{n \text{ terms}}$. In this paper, we are interested in the outer automorphism groups of Artin groups. In recent years, broadly inspired by the study of $\Out(F_n)$, there has been much study of the outer automorphism groups of \emph{right-angled} Artin groups, that is, Artin groups where each edge label is 2 (see for example \cite{servatius1989automorphisms, laurence1995generating, day2019relative, bregman2023raagouterspace, fioravanti2025growth}).  In this article we are interested in the orthogonal case, where $A_\Gamma$ is of \emph{large-type}, meaning no edge label is 2. We build on the author's previous work \cite{jones2026vf}, but this article can be read independently.

We always restrict to the case where $A_\Gamma$ is one-ended (equivalently, where $\Gamma$ is connected \cite{behrstock2009thick}); if it is not, then it splits as a free product, and one should turn to the tools for studying outer automorphism groups of free products (see for example \cite{guirardel2007outer}). Furthermore we must make the technical assumption that $A_\Gamma$ is \emph{chunk-rigid}. Conjecturally all large-type Artin groups are chunk-rigid, and this conjecture is known to hold if $\Gamma$ is triangle-free \cite{crisp2005automorphisms}, or if every label is at least 6 \cite{blufstein2023parabolicsinside}. We postpone all further discussion until Section \ref{sec:preliminariesOut}.

Our first main result is to find an explicit formula for the virtual cohomological dimension (VCD) of $\Out(A_\Gamma)$, depending only on quantities which can be easily read off of the defining graph. The VCD is a natural notion of dimension for groups, see Section \ref{sec:vcd}.

\begin{theorem}(Theorem \ref{thm:vcd})\label{thmintro:vcd}
    Suppose $A_\Gamma$ is a large-type, chunk-rigid, one-ended Artin group, which is not isomorphic to $\mathbb{Z}$ or a dihedral Artin group. Then $$\vcd(\Out(A_\Gamma)) = c(\Gamma) + 2bc(\Gamma) - d(\Gamma) - 3,$$ where $c(\Gamma)$, $bc(\Gamma)$ and $d(\Gamma)$ count the number of chunks, big chunks and dihedral chunks of $\Gamma$, respectively.
\end{theorem}

A chunk (respectively big chunk) is a maximal connected subgraph of $\Gamma$ with no separating edges or vertices (respectively no separating vertices). A dihedral chunk is a chunk consisting of a single edge. All of the quantities appearing in the statement are easily read from the graph $\Gamma$, see the following example for an explicit computation.

\begin{example}
    Take $A_\Gamma$ the Artin group associated to the defining graph $\Gamma$ from Figure \ref{fig:example}. The labels do not matter for the calculation, so take them all to be 6 (so that Theorem \ref{thmintro:vcd} applies). The graph $\Gamma$ has 3 big chunks, circled in red. It has 4 chunks, one for each triangle and one for the edge not contained in a triangle. The final chunk is dihedral. Thus $$\vcd(\Out(A_\Gamma)) = 4 + 6 - 1 - 3 = 6.$$

    \begin{figure}[h]
        \centering

\tikzset{every picture/.style={line width=0.75pt}} 

\begin{tikzpicture}[x=0.75pt,y=0.75pt,yscale=-1,xscale=1]

\draw   (248.04,42.86) -- (302.67,8.22) -- (302.2,78.22) -- cycle ;
\draw   (69.13,42.02) -- (123.76,7.38) -- (123.3,77.38) -- cycle ;
\draw   (178.23,42.93) -- (123.76,7.38) -- (123.3,77.76) -- cycle ;
\draw    (248.04,42.86) -- (178.23,42.93) ;
\draw  [color={rgb, 255:red, 208; green, 2; blue, 27 }  ,draw opacity=1 ][dash pattern={on 4.5pt off 4.5pt}] (52.67,44.26) .. controls (52.67,21.66) and (83.31,3.33) .. (121.1,3.33) .. controls (158.89,3.33) and (189.53,21.66) .. (189.53,44.26) .. controls (189.53,66.86) and (158.89,85.18) .. (121.1,85.18) .. controls (83.31,85.18) and (52.67,66.86) .. (52.67,44.26) -- cycle ;
\draw  [color={rgb, 255:red, 208; green, 2; blue, 27 }  ,draw opacity=1 ][dash pattern={on 4.5pt off 4.5pt}] (163.03,42.9) .. controls (163.03,33.51) and (185.46,25.9) .. (213.13,25.9) .. controls (240.8,25.9) and (263.23,33.51) .. (263.23,42.9) .. controls (263.23,52.29) and (240.8,59.9) .. (213.13,59.9) .. controls (185.46,59.9) and (163.03,52.29) .. (163.03,42.9) -- cycle ;
\draw  [color={rgb, 255:red, 208; green, 2; blue, 27 }  ,draw opacity=1 ][dash pattern={on 4.5pt off 4.5pt}] (239.7,43.87) .. controls (239.7,21.06) and (263.24,2.56) .. (292.28,2.56) .. controls (321.32,2.56) and (344.87,21.06) .. (344.87,43.87) .. controls (344.87,66.69) and (321.32,85.18) .. (292.28,85.18) .. controls (263.24,85.18) and (239.7,66.69) .. (239.7,43.87) -- cycle ;

\draw (16,34.73) node [anchor=north west][inner sep=0.75pt]    {$\Gamma \ =$};

\end{tikzpicture}

        \caption{A defining graph, where each edge label is 6. The big chunks are circled.}
        \label{fig:example}
    \end{figure}
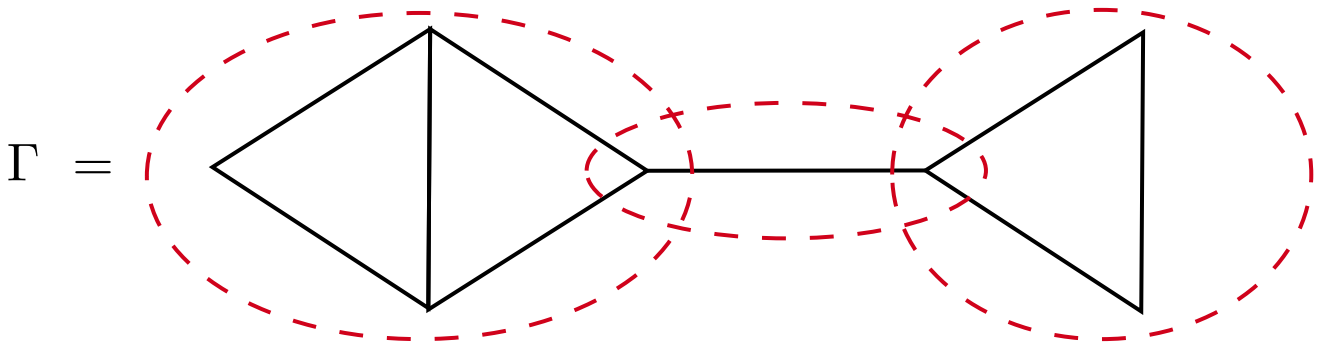
\end{example}

The virtual cohomological dimension of $\Out(F_n)$ was first computed by Culler and Vogtmann, in their landmark paper which introduced the Outer space $\mathcal{CV}_n$ \cite{culler1986moduli}. They upper bound $\vcd(\Out(F_n))$ using the dimension of Outer space, and find a lower bound by exhibiting a free abelian subgroup realising the VCD. This free abelian subgroup is generated by Dehn twist automorphisms. Our strategy is similar, and we obtain the following corollary. Recall that a visual splitting is a graph of groups decomposition where each vertex and edge group is a standard parabolic subgroup. 

\begin{corollary}\label{corintro:realisevcd}
    Suppose $A_\Gamma$ is a large-type, chunk-rigid, one-ended Artin group. Then there is a free abelain subgroup generated by Dehn twists with respect to a (single) visual splitting, whose rank realises $\vcd(\Out(A_\Gamma))$.
\end{corollary}

The topological space we use to find the upper bound is a \emph{deformation space} in the sense of Forester \cite{forester2002deformation}. Deformation spaces are spaces of actions on trees, and generalise Culler and Vogtmann's Outer space. Deformation spaces were first used to study automorphisms of large-type Artin groups in the author's earlier work \cite{jones2026vf}, where,  for each Artin group $A_\Gamma$ as in Theorem \ref{thmintro:vcd}, $\Out(A_\Gamma)$ is shown to be virtually of type F. In particular, this implies that the VCD is finite. The deformation space considered in that paper does not realise the virtual cohomological dimension of $\Out(A_\Gamma)$, so we must consider a new deformation space to prove Theorem \ref{thmintro:vcd}. We call this new space $\mathcal{D}_Z$, the deformation space of cyclic visual splittings. It was considered in a slightly different context in \cite{jones2026combination}, and is closely related to the cyclic JSJ decomposition described in \cite{jones2025jsj}.

In the course of proving Theorem \ref{thmintro:vcd}, the first step is to consider the case when $\Out(A_\Gamma)$ is virtually abelian. We completely characterise this property in terms of the graph $\Gamma$ showing that, outside of exceptional cases when $\Gamma$ is a line, this occurs precisely when $\Gamma$ is connected and has no separating vertices (meaning it consists of a single big chunk). As soon as $\Out(A_\Gamma)$ is not virtually abelian we show that this is true in a strong sense: it contains a non-abelian free subgroup.

\begin{theorem}(Theorem \ref{thm:abelianClassification})\label{thmintro:abelianClassification}
    Suppose $A_\Gamma$ is a large-type, chunk-rigid Artin group. Then if $\Gamma$ is connected and either\begin{enumerate}
        \item $\Gamma$ has no separating vertices, or,
        \item\label{item:line} $\Gamma$ is a line, where every edge not terminating in a leaf has an even label,
    \end{enumerate} then $\Out(A_\Gamma)$ is virtually abelian. Otherwise, $\Out(A_\Gamma)$ contains a non-abelian free subgroup.
\end{theorem}

Theorem \ref{thmintro:abelianClassification} is reminiscent of the famous Tits alternative. A group $G$ is said to satisfy the Tits alternative if each of its subgroups is either virtually solvable, or contains a non-abelian free subgroup. Tits showed that linear groups (over any field) satisfy the Tits alternative \cite{tits1972free}. We remark that this in particular includes $\mathrm{GL}_n(\mathbb{Z})$, which is naturally isomorphic to $\Out(\mathbb{Z}^n)$. Bestvina, Feighn and Handel established the corresponding result for $\Out(F_n)$ \cite{bestvina2000tits, bestvina2005tits}. Our final result is to show that $\Out(A_\Gamma)$ satisfies the Tits alternative. 

\begin{theorem}(Theorem \ref{thm:tits})\label{thmintro:tits}
    Suppose $A_\Gamma$ is a large-type, chunk-rigid Artin group. The group $\Out(A_\Gamma)$ satisfies the Tits alternative.
\end{theorem}

The proof, again, utilises the deformation space of cyclic splittings $\mathcal{D}_Z$, and uses the Tits alternative for $\Out(F_n)$ as a key ingredient. Notice that in this theorem we do not have to assume that $A_\Gamma$ is one-ended; this is because Horbez showed that the outer automorphism group of a free product satisfies the Tits alternative, given the Tits alternative for each Grushko factor and its outer automorphism group \cite{horbez2025tits}. The Tits alternative is known for large-type Artin groups by work of Martin \cite{martin2024tits}.

\begin{remark}
    Virtually solvable subgroups of $\Out(F_n)$ are in fact virtually abelian \cite{bestvina2004solvable}. By following the proof of Theorem \ref{thmintro:tits}, one can use this to show that, if $A_\Gamma$ is a one-ended Artin group as in the statement, virtually solvable subgroups of $\Out(A_\Gamma)$ have a finite index subgroup of derived length at most 3. It would be interesting to know if they are virtually abelian.
\end{remark}

In the special case that $\Gamma$ is triangle-free and contains no separating edges, An and Cho showed that $A_\Gamma$ was virtually abelian, finding an explicit finitely generated finite index free-abelian subgroup generated by Dehn twists \cite{an2022automorphismgroupsartingroups}. In particular, this implies each of our main results in that case. We also remark that $\Out(A_\Gamma)$ has also been shown to be finite for various large-type Artin groups $A_\Gamma$ \cite{crisp2005automorphisms, vaskou2023automorphisms, huang2024twistless, blufstein2024homomorphisms}. Our results are the first of their kind for large-type (in fact, to our knowledge, non-right angled) Artin groups whose outer automorphism groups are not virtually abelian. 

Analogues of our results are known for right-angled Artin groups. Let $A_\Gamma$ be a right-angled Artin group. The virtual cohomological dimension of $\Out(A_\Gamma)$ can be determined algorithmically, by work of Day, Sale and Wade \cite{day2021calculating}. Their result also applies to the subgroup $U(A_\Gamma) \leq \Out(A_\Gamma)$ consisting of untwisted (or coarse-median preserving \cite{fioravanti2024coarse}) automorphisms. Charney, Stambaugh and
Vogtmann introduced the untwisted outer space for right-angled Artin groups \cite{charney17untwisted}, which acts as an analgoue of Outer space for $U(A_\Gamma)$. In some cases the consequent upper bound on $\vcd(U(A_\Gamma))$ realises the VCD \cite{millard2021cube}, but this is not true in general. Indeed, Corrigan exhibited examples where the gap between the upper bound provided by untwisted outer space and the actual VCD of $U(A_\Gamma)$ is arbitrarily large, and showed how to deformation retract the spine onto a VCD-realising complex in many cases \cite{corrigan2026realising}. The full Outer space for right-angled Artin groups, introduced by Bregman, Charney and Vogtmann \cite{bregman2023raagouterspace}, has no known cocompact spine, so cannot be used to study $\vcd(\Out(A_\Gamma))$. In the direction of our last theorem, $\Out(A_\Gamma)$ is also known to satisfy the Tits alternative, by work of Horbez, building on work of Charney and Vogtmann \cite{charney2011subgroups, horbez2025tits}. 

The structure of the paper is as follows. In Section \ref{sec:preliminaries}, we collect various known results we will need about virtual cohomological dimension, deformation spaces, and Artin groups. Much of this section is standard, although in Section \ref{sec:preliminariesOut} we recall definitions from \cite{jones2026vf} and \cite{jones2025jsj} which we will frequently refer to throughout the article.

In Section \ref{sec:vabelian} we consider the VCD of $\Out(A_\Gamma)$ in the case where it is virtually abelian; our work in later sections will be to reduce to this case. We also prove Theorem \ref{thmintro:abelianClassification}. The deformation space $\mathcal{D}_{Z}$ is introduced in Section \ref{sec:newDeformationSpace}. In Section \ref{sec:pointStabs} we calculate the VCD of the $\Out(A_\Gamma)$-stabilisers of points in $\mathcal{D}_Z$; it turns out these depend on the VCD of $\Out(A_\Lambda)$, where $A_\Lambda$ is a parabolic subgroup of $\Out(A_\Gamma)$ with virtually abelian outer automorphism group. We bring all of these pieces together in Section \ref{sec:computing}, proving Theorem \ref{thmintro:vcd} and Corollary \ref{corintro:realisevcd}. The key step is controlling the stabilisers of higher dimensional simplices in $\mathcal{D}_Z$, by arguing that we can concentrate all of the VCD into the point stabilisers, which were studied in the previous section. Finally, in Section \ref{sec:titsAlternative}, we use the machinery developed during the article to deduce Theorem \ref{thmintro:tits} from the analogous result for $\Out(F_n)$.

\section*{Acknowledgements}

I am grateful to Radhika Gupta, who was the first (of several people) to suggest that techniques from \cite{jones2026vf} could be used to compute the virtual cohomological dimension of $\Out(A_\Gamma)$. I am also thankful to Gabriel Corrigan for useful conversations about the VCD of outer automorphism groups of RAAGs. I would particularly like to thank Kevin Li, who suggested using \cite[Theorem 5.5]{bieri1976homological} and \cite{jensen2005cohomology} to complete the proof of Proposition \ref{prop:vcdStabs}.

This work was supported by the Heilbronn Institute for Mathematical Research. I would also like to acknowledge University of M\"unster for their hospitality during the conference Model Theory Meets Geometric Group Theory, where this project was conceived. 

No large language models were used in any part of the research or writing of this paper.

\section{Preliminaries}\label{sec:preliminaries}

We recall all of the background required for the remainder of the article. Section \ref{sec:vcd} deals with virtual cohomological dimension; Sections \ref{sec:deformation}, \ref{sec:treepreserve}, and \ref{sec:treeofcylinders} are about deformation spaces; and Section \ref{sec:artin} is about Artin groups. These sections are standard, and a reader with a  background in the relevant topics can skip them. Section \ref{sec:preliminariesOut} recalls in detail many definitions and results of \cite{jones2026vf, jones2025jsj}, which will be used heavily throughout the rest of the article. As such this section should be read carefully.

\subsection{Virtual cohomological dimension}\label{sec:vcd}

The \emph{cohomological dimension} of a group $G$, $\cd(G)$, is the maximal $n$ such that $H^n(G, \mathbb{Z})$ is non-trivial. If there is no such minimum we write $\cd(G) = \infty$. The \emph{virtual cohomological dimension} of $G$, $\vcd(G)$, is the minimal cohomological dimension of any finite index subgroup. It is a theorem of Serre that if two finite index subgroups $H, H' \leq G$ both have finite cohomological dimension, then their dimensions agree \cite{serre2006cohomologie}. As such, to compute $\vcd(G)$ it is sufficient to find $\cd(H)$ where $H$ is any finite index subgroup such that the latter quantity is finite.

\begin{remark}
    One can check that, if $G$ has torsion, then $\cd(G) = \infty$. Hence if $G$ is a group with torsion, but a finite index torsion free subgroup is torsion free and has finite cohomological dimension, then $\vcd(G)$ is a sensible cohomological notion of dimension for $G$.
\end{remark}

The following fact is standard.

\begin{lemma}
    If $H \leq G$, then $\cd(H) \leq \cd(G)$.
\end{lemma}

It is easy to check that $\cd(\mathbb{Z}^n) = n$, so the (virtual) cohomological dimension of a group $G$ upper bounds the rank of a free abelian subgroup of $G$. A common strategy to lower bound the virtual cohomological dimension is to exhibit a suitable free abelian subgroup.

Since one can use a classifying space to compute group cohomology, the (cellular) dimension of a free, contractible $G$-CW complex provides an upper bound for the cohomoligical dimension $G$. The following version of Brown's criterion adapts this observation to a (not necessarily free) $G$-CW complex. 

\begin{proposition}\cite[p. 188]{brown1982cohomology}\label{prop:vcdbrown}
    Suppose $G$ is a group and $X$ is a contractible $G$-CW complex. Then, $$\cd(G) \leq \sup \{\cd(\Stab{G}{\sigma}) + \dim(\sigma) \mid \sigma \text{ is a cell of $X$}\}.$$
\end{proposition}

The final theorem of this subsection shows that, in certain conditions, cohomological dimension behaves well with respect to short exact sequences. This theorem is the only part of the paper where we have to consider cohomology over rings other than $\mathbb{Z}$.

\begin{theorem}\cite[Theorem 5.5]{bieri1976homological}\label{thm:sescd}
    Let $1 \rightarrow N \rightarrow G \rightarrow Q \rightarrow 1$ be a short exact sequence. Suppose $N$ is of type FP over $\mathbb{Z}$, and that $H^n(N, \mathbb{Z}N)$ is $\mathbb{Z}$-free for $n = CD_\mathbb{Z}(N)$. Suppose further that $CD_{\mathbb{Z}}(Q) < \infty$. Then $CD_{\mathbb{Z}}(G) = CD_{\mathbb{Z}}(Q) + CD_{\mathbb{Z}}(N).$
\end{theorem}

\subsection{Deformation spaces}\label{sec:deformation}

A $G$-tree is a simplicial tree with a $G$-action. Our $G$-trees are always \emph{without inversions}, meaning any edge fixed setwise by the action of a group element is fixed pointwise. Our actions also have no \emph{redundant vertices}, meaning there are no valence 2 vertices with the same stabiliser as both incident edges. Often we will ask our $G$-trees to be \emph{minimal}, meaning there is no proper, $G$-invariant subtree.

We now introduce the notion of a deformation space, originally due to Forester \cite{forester2002deformation}. Given a group $G$, an associated deformation space is a simplicial complex, where vertices are equivalence classes of $G$-trees. In good cases, such spaces have a (right) $\Aut(G)$ action, with $\phi \in \Aut(G)$ acting by pre-composition, and this descends to an action of $\Out(G)$. We call such deformation spaces canonical. 

\begin{remark}
    In this section, and throughout the paper, we are considering simplicial $G$-trees, not metric $G$-trees. As such, what we call a deformation space may more accurately be called the simplicial spine. 
\end{remark}

Before defining deformation spaces, we will need the following move between $G$-trees.

\begin{definition}\label{def:collapse}
    Let $T$ be a $G$-tree, and $e = \{u,v\} \in E(T)$ be an edge such that $u$ and $v$ are in different $G$-orbits, and $\Stab{T}{u} \leq \Stab{T}{v}$. We say the $G$-tree $T'$ obtained by collapsing each edge in the orbit of $e$ is an \emph{elementary collapse} of $T$.

    We say $T$ is an \emph{elementary expansion} of $T'$ if there is an elementary collapse from $T'$ to $T$.

    If there is a sequence of elementary collapses and expansions taking $T$ to $T'$, we say that they differ by an \emph{elementary deformation}.
\end{definition}

\begin{definition}\label{def:deformationSpace}
    Let $T$ be a cocompact $G$-tree. Then the \emph{deformation space} $\mathcal{D}_T$ associated to $T$ is the following simplicial complex. Let $V(\mathcal{D}_T)$ be the set of equivalence classes up to equivariant isometry of minimal $G$-trees related to $T$ by an elementary deformation. Whenever there is a sequence of trees $T_1, \dots T_n$ such that $T_{i+1}$ can be obtained from $T_i$ by a sequence of elementary collapses, glue an $n$-simplex with vertices $[T_1], \dots [T_n]$. 
\end{definition}

More concisely, the deformation space $\mathcal{D}$ is the simplicial realisation on the partial order on its vertex set induced by elementary collapses. Slightly abusing notation, we will often conflate trees with their equivalence classes. 

\begin{remark}\label{rem:bettiNumber}
    Notice that neither expansion nor collapse moves change the Betti number of the quotient $T/G$ (which we will simply refer to as the Betti number of the $G$-tree $T$). As such, the Betti number is a deformation space invariant.
\end{remark}

A deformation space is called \emph{irreducible} if it contains some $G$-tree $T$ on which a non-abelian free subgroup of $G$ acts freely. A particularly well understood subclass of deformation spaces are the \emph{non-ascending} ones, introduced in \cite{guirardel2007deformation}. Rather than give the definition, which we will not need, we state the following sufficient condition to be non-ascending, which all of our deformation spaces will satisfy.

\begin{lemma}\label{lem:sufficientForNonAscending}
    Suppose $\mathcal{D}$ is an irreducible deformation space of Betti number 0. Then $\mathcal{D}$ is non-ascending. 
\end{lemma}
\begin{proof}
    The hypotheses are a strengthening of the hypotheses for being non-ascending given by \cite[Proposition 7.1(1)]{guirardel2007deformation}.
\end{proof}

The following is a useful characterisation of which $G$-trees lie in a given deformation space.

\begin{theorem}\cite{forester2002deformation}\label{thm:forester}
    Let $T$ and $T'$ be cocompact $G$-trees. The following are equivalent:

    \begin{enumerate}
        \item $T$ and $T'$ are related by an elementary deformation.
        \item $T$ and $T'$ have the same elliptic subgroups.
    \end{enumerate}
\end{theorem}

A striking feature of deformation spaces is that they are contractible. This will be imperative to our strategy of using a deformation space to calculate the virtual cohomological dimension.

\begin{theorem}\label{thm:contractible}\cite[Theorem 6.1]{guirardel2007deformation}
    Any deformation space $\mathcal{D}$ is contractible.
\end{theorem}

We will need several more notions from \cite{forester2002deformation} and \cite{guirardel2007deformation}, which are standard in the theory of deformation spaces.

\begin{definition}
    A $G$-tree $T$ is \emph{reduced} if no elementary collapse moves are possible.
\end{definition}

In non-ascending deformation spaces, reduced trees are related by slide moves.

\begin{definition}\label{def:slideMoves}
    A \emph{slide move} on a $G$-tree $T$ is a specific kind of elementary deformation consisting of the following sequence of an elementary expansion followed by an elementary collapse.

    Take $e = \{v,u\}$ an edge in $T$. Take $\{f_i\}_{i \in I}$ to be distinct edges, each in distinct orbits from each other and $e$, such that each $f_i$ has $v$ as an endpoint. Further assume that for all $i \in I$, $G_{f_i} \leq G_e$. Now perform an elementary expansion at $v$ along $G_e$, to obtain an intermediate tree $T'$ with edges $e' = \{v,v'\}$, $e = \{v', u\}$, and each $f_i$ having an endpoint at $v'$. Finally collapse $e$ to complete the slide. The effect is of sliding the edges $f_i$ along the edge $e$.
\end{definition}

\begin{theorem}\label{thm:slideMoves}\cite[Theorem 7.2]{guirardel2007deformation}
     Suppose $T_1$, $T_2$ are reduced $G$-trees in the same non-ascending deformation space $\mathcal{D}$. Then one can get from $T_1$ to $T_2$ by a series of slide moves, passing only through reduced $G$-trees.
\end{theorem}

\begin{definition}
    Given a $G$-tree $T$, we say (the orbit of) an edge $e$ is \emph{surviving} if there exists a sequence of elementary collapses from $T$ to a reduced tree, such that $e$ is not collapsed.

    We say $T$ is \emph{surviving} if every orbit of edges is surviving.
\end{definition}

\begin{theorem}\label{survivingSubcomplex}\cite[Theorem 7.6]{guirardel2007deformation}
    Consider a non-ascending deformation space $\mathcal{D}$ and let $\mathcal{F}$ be the subspace consisting of surviving $G$-trees. Then $\mathcal{F}$ is a finite dimensional, $\OutD(G)$ equivariant, deformation retract of $\mathcal{D}$.
\end{theorem}

Notice that the $\Out^\mathcal{D}(G)$-equivariance means that the action of $\Out^\mathcal{D}(G)$ on $\mathcal{D}$ restricts to an action on $\mathcal{F}$. In particular, if $\mathcal{D}$ is $\Out(G)$ invariant then so is $\mathcal{F}$. 

\subsection{Automorphisms preserving a tree}\label{sec:treepreserve}

Given a $G$-tree $T$, we write $\Out^T(G)$ for the subgroup of $\Out(G)$ which preserves $T$. That is, the subgroup consisting of outer classes $[\phi]$ such that the $G$-tree obtained by pre-composing the $G$-action on $T$ by $\phi$ is equivaraiantly isometric to $T$. If $T$ belongs to an $\Out(G)$-invariant deformation space, then $\Out^T(G)$ is just the point stabiliser of $T$ under the $\Out(G)$-action.

The subgroup $\Out^T(G)$, which we call the \emph{subgroup of automorphisms preserving the tree $T$}, can be understood by a filtration we now describe. For this section we follow \cite{levitt2005pointstabilisers}, although many of these ideas originally appeared in \cite{bass96stabiliers}. We assume for this section that $T$ is minimal and not a line, and write $\Gamma$ for the quotient graph-of-groups $T//G$.

There is an induced action of $\Out^T(G)$ on the graph $T/G$, since our assumptions ensure that for each $\phi \in \Aut^T(G)$ there is a unique equivariant isometry between $T$ and the $G$-tree obtained by twisting the $G$-action by $\phi$, and this induces a permutation of the orbits and hence the quotient. We write $\Out^T_0(G) \leq \Out^T(G)$ for the kernel of this action of $\Out^T(G)$. By definition, $\Out^T_0(G)$ are the equivalance classes of automorphisms in $\Aut^T(G)$ where the associated equivariant isometry is orbit preserving.

Since the subgroup $\Out^T_0(G)$ preserves vertices of $\Gamma$, there is homomorphism, $$\rho_T: \Out^T_0(G) \rightarrow \Pi_{v \in V(\Gamma)} \Out(\Gamma_v),$$ where on each factor of the co-domain, $\rho_T([\varphi])$ corresponds to the outer automorphism class $[\varphi]$ induces on the corresponding vertex groups. We write $\Out^T_{0,+}(G)$ for the kernel of $\rho_T$. To describe this kernel we will need the notion of a bitwist.

\begin{definition}
    Let $T$ be a $G$-tree such that the quotient is a tree, and $e = \{u,v\}$ be an edge in $T$. View $G$ as an amalgam over $\Stab{G}{e}$, with one factor containing $\Stab{G}{u}$ and the other containing $\Stab{G}{v}$. Then given $z \in \Stab{G}{u}$ and $z' \in \Stab{G}{v}$ each normalising the included copy of $\Stab{G}{e}$ and furthermore inducing the same automorphism on $\Stab{G}{e}$ via conjugation, the corresponding \emph{bitwist} $D_{z,z'}$ is the automorphism which acts as conjugation by $z$ on the $\Stab{G}{u}$ factor and conjugation by $z'$ on the $\Stab{G}{v}$ factor.

    A bitwist is called a \emph{twist} if it is of the form $D_{z,1}$.
\end{definition}

\begin{proposition}\cite[Proposition 2.2]{levitt2005pointstabilisers}\label{prop:kerBitwists}
    The subgroup $\Out^T_{0,+}(G)$ is generated by all of the bitwists around edges of $\Gamma$.
\end{proposition}

In desirable situations, the Dehn twists alone are sufficient to generate $\Out^T_{0,+}(G)$. The subgroup of $\Out^T_{0,+}(G)$ generated by the Dehn twists has an explicit description as follows. We say that a $G$-tree $T$ is a \emph{mapping torus} if $T$ is a line and $G$ acts by translations.

\begin{theorem}\cite[Proposition 3.1]{levitt2005pointstabilisers}\label{thm:twistSubgroup}
    Let $T$ be a minimal $G$-tree and not a mapping torus, and $\Gamma$ be the corresponding graph-of-groups. Then $\mathcal{T}$, the subgroup of $\Out^T(G)$ generated by the Dehn twists, is a quotient of $\Pi_{e \in E} C_{A_{\iota(e)}}(A_e) \times C_{A_{\tau(e)}}(A_e)$, where $E$ is the set of edges of $\Gamma$ (each assigned an arbitrary origin vertex $\iota(e)$ and terminal vertex $\tau(e)$). In particular if $G$ is centreless, $$\mathcal{T} = \Pi_{e \in E} C_{A_{\iota(e)}}(A_e) \times C_{A_{\tau(e)}}(A_e) / (\Pi_{v \in V} Z(A_v) \times \Pi_{e \in E} Z(A_e)),$$ where the centres of the edge and vertex stabilisers embed into the product of centralisers diagonally.
\end{theorem}

\subsection{Trees of Cylinders}\label{sec:treeofcylinders}

In general, even if we have a canonical deformation space, there will be no canonical tree (that is, no tree left invariant by the action of the outer automorphism group). In this section we discuss a construction from \cite{guirardel2011cylinder} which allows us to produce a canonical tree, at the cost of potentially moving to a different deformation space with more elliptic subgroups.

The idea of the construction is that we will take a $G$-tree, and collapse subtrees to a point when all of their edge stabilisers are related by a so-called admissible equivalence relation, which we now define. 

\begin{definition}\label{def:admissibleEquivalence}
    Let $\mathcal{E}$ be a class of subgroups of a group $G$ closed under conjugation. An \emph{admissible equivalence relation} is an equivalence relation $\sim$ such that, for each $A, B \in \mathcal{E}$:

    \begin{enumerate}
        \item If $A \sim B$, then for all $g \in G$, $A^g \sim B^g$. 
        \item If $A \leq B$, then $A \sim B$.
        \item Suppose $A \sim B$ and $T$ is any $G$-tree. If $a, b \in T$ are points fixed by $A$ and $B$ respectively,  for each edge $e \subseteq [a,b]$, $\Stab{T}{e} \sim A$.  
    \end{enumerate}
\end{definition}

\begin{definition}\label{def:cylinder}
    Let $T$ be a $G$-tree and let $\mathcal{E}$ be the set of edge stabilisers, equipped with an admissible equivalence relation. Then a cylinder is an equivalence class of edges under $\sim_T$, where $e \sim_T f$ if $\Stab{T}{e} \sim \Stab{T}{f}$. We denote the cylinder containing an edge $e$ by $C_e$.
\end{definition}

It follows from the third item of Definition \ref{def:admissibleEquivalence} that cylinders are subtrees.

\begin{definition}\label{def:Tc}
    Let $T$ be a $G$-tree and let $\mathcal{E}$ be the set of edge stabilisers, equipped with an admissible equivalence relation. Define $T_c$ to be the following tree. Take the vertex $V(T_c)$ to be $V_0 \sqcup V_1$ where:

    \begin{enumerate}
        \item $V_0$ is the set of vertices of $T$ contained in at least 2 cylinders of $T$;
        \item $V_1$ is the set of cylinders.
    \end{enumerate}

    Add an edge $\{x,y\}$ of $T_c$ for each $x \in V_0$ and $y \in V_1$ such that the vertex $x$ is contained in the cylinder $y$.
\end{definition}

One easily checks that $T_c$ is a tree. In fact it is a a $G$-tree, since point (1) of Definition \ref{def:admissibleEquivalence} ensures that the $G$ action on $T$ preserves the set of cylinders, and hence it also preserves the intersection of cylinders.

We record the following important facts about $T_c$.

\begin{theorem}\cite[Theorem 1]{guirardel2011cylinder}\label{thm:TcInvariant}
    Let $T$ be a minimal $G$-tree as in Definition \ref{def:Tc}. Then  $T_c$ is minimal and depends only on the deformation space containing $T$. Furthermore, if $\mathcal{D}$ is $\Out(G)$ invariant, then so is $T_c$.
\end{theorem}

\subsection{Artin groups}\label{sec:artin}

Recall the definition on of an Artin group.

\begin{definition}
    A \emph{defining graph} is an finite, undirected simplicial graph $\Gamma$, where each edge $\{a,b\}$ has a label $m_{ab} \in \mathbb{Z}_{\geq 2}$.

    Associated to each defining graph is the \emph{Artin group} $A_\Gamma$ given by the presentation: $$\langle V(\Gamma) \ | \ \Pi(a,b,m_{ab}) = \Pi(b,a,m_{ab}), \forall \{a,b\} \in E(\Gamma) \rangle,$$ where we recall $\Pi(s,t,n)$ denotes the word $\underbrace{sts\cdots}_{n \text{ terms}}$.

    We say a group $A$ is an \emph{abstract Artin group} if there exists a defining graph $\Gamma$ and an isomorphism $A \cong A_\Gamma$.
\end{definition}

We now fix some standard terminology. 

The group elements $V(\Gamma)$ are called the \emph{standard generators} of $A_\Gamma$. Given $\Gamma' \leq \Gamma$ an induced subgraph, we call the subgroup of $A_\Gamma$ generated by the generators corresponding to vertices of $\Gamma'$ a \emph{standard parabolic subgroup}. It turns out that the standard parabolic subgroup generated by $V(\Gamma')$ is isomorphic to the Artin group $A_{\Gamma'}$ \cite{van1983homotopy}. As such, we will often denote standard parabolic subgroups by $A_{\Gamma'}$, or sometimes $A_{V(\Gamma')}$ if we want to emphasise the generators but not the graph. A conjugate of a standard parabolic subgroup is simply called a \emph{parabolic subgroup}.

An Artin group is said to be of \emph{large-type} if every label on some (equivalently any \cite{martin2024characterising}) defining graph is at least 3. An Artin group is said to be of spherical type if the quotient Coxeter group obtained by imposing that all standard generators are of order 2 is finite. The only non-trivial Artin groups of both spherical and large-type are $\mathbb{Z}$, and the so called \emph{dihedral} Artin groups, whose defining graph is a single edge.

We will make use of the following theorems about parabolic subgroups of Artin groups. Theorem \ref{largeParabolicIntersection} is conjectured to hold without the large-type assumption.

\begin{theorem}\cite[Theorem A]{cumplido2023parabolic}\label{largeParabolicIntersection}
    Let $A_\Gamma$ be a large-type Artin group. Then the intersection of an arbitrary set of parabolic subgroups of $A_\Gamma$ is again a parabolic subgroup of $A_\Gamma$.
\end{theorem}

The next theorem says that if one parabolic subgroup is contained in another, then the former is a parabolic subgroup with respect to the latter.

\begin{theorem}\cite{blufstein2023parabolicsinside}\label{thm:parabolicsInside}
\    Suppose $A_\Gamma$ is an Artin group, and $A_{\Gamma'}$ is a standard parabolic subgroup. Suppose further that $gA_\Lambda g^{-1}$ is a parabolic subgroup of $A_\Gamma$, such that we have $gA_\Lambda g^{-1} \leq A_{\Gamma'}$. Then $gA_\Lambda g^{-1} = hA_{\Gamma''}h^{-1}$, where $h \in A_{\Gamma'}$ and $\Gamma'' \leq \Gamma'$ is an induced subgraph.
\end{theorem}

We conclude this section by recalling some results about normalisers and centralisers of parabolic subgroups.

\begin{lemma}\cite{paris1997parabolic, godelle2007normalisers }\label{lem:normalisers}
    Suppose $A_\Gamma$ is a large-type Artin group and $A_\Lambda \leq A_\Gamma$ is a parabolic subgroup with $|V(\Lambda)| \geq 2$. Suppose that $g \in A_\Gamma$ and $gA_\Lambda g^{-1} = A_{\Lambda'}$. Then $\Lambda = \Lambda'$ and $g \in A_\Lambda$.
\end{lemma}

\begin{lemma}\cite[Corollary 34]{cumplido2023centraliser}\label{lem:centralisers}
    Suppose $A_\Gamma$ is a large-type Artin group, and $s$ is a standard generator. Suppose that $g \in A_\Gamma$ and $gA_sg^{-1} \leq A_s$. Then $g \in C_{A_\Gamma}(s) = \langle s \rangle \times F$, where $F$ is a finitely generated free group that can be described explicitly. If $s$ has valence at least 2 in $\Gamma$, then $F$ is non-abelian.
\end{lemma}
\begin{proof}
    This is exactly \cite[Corollary 34]{cumplido2023centraliser}, along with the observation that if $gsg^{-1} = s^k$, then $gsg^{-1} = s$, due to the conjugation-invariant homomorphism from $A_\Gamma$ to $\mathbb{Z}$ sending each standard generator to 1.
\end{proof}

The explicit description of $F$ is technical and we will not need it.

To complete our understanding of the centralisers of parabolic subgroups it suffices to understand the centres of parabolic subgroups.

\begin{lemma}\cite{godelle2012basic}\label{lem:centresOfArtin}
    Suppose $A_\Gamma$ is a large-type Artin group. Then $A_\Gamma$ is centreless, unless $\Gamma$ consists of a single vertex or a single edge, in which case $A_\Gamma$ has a cyclic centre.
\end{lemma}

\subsection{Outer automorphism groups of Artin groups}\label{sec:preliminariesOut}

In this subsection we recall an important class of splittings for Artin groups, called visual splittings. We then recall various deformation spaces associated to these splittings, which were previously discussed in \cite{jones2026vf, jones2025jsj}. From here, for much of the article, we will prefer to work with one-ended Artin groups. We recall that an Artin group $A_\Gamma$ is one-ended if and only if $\Gamma$ is connected (see Remark \ref{remark:grushko}). If $\Gamma$ is not connected then $A_\Gamma$ splits as a free product; the outer automorphism groups of free products can be studied using a deformation space of free splittings, see \cite{guirardel2007outer}.

An Artin group $A_\Gamma$ can split as an amalgamated product over standard parabolic subgroups in a way that can be read from the graph. 

\begin{definition}\label{def:visualSplitting}
    Given a defining graph $\Gamma$ and induced subgraphs $\Gamma_1$, $\Gamma_2$ such that $\Gamma_1 \cup \Gamma_2 = \Gamma$, we call the amalgamated product decomposition of $A_\Gamma$ given by $A_{\Gamma} = A_{\Gamma_1} *_{A_{\Gamma_1 \cap \Gamma_2}} A_{\Gamma_2}$ a \emph{visual splitting}. 
\end{definition}

We will be particularly interested in visual splittings over spherical parabolic subgroups, which in the large-type case correspond to splittings over edges and vertices in the defining graph which are separating in the following sense.

\begin{definition}\label{def:separating}
    Given a connected graph $\Gamma$, a subgraph $\Gamma'$ is \emph{separating} if $\Gamma \setminus\mathrm{Star}(\Gamma')$ is disconnected. 
\end{definition}

Conjecturally, the behaviour of the outer automorphism group is entirely governed by such splittings. To make this precise we will need several more definitions.

\begin{definition}\label{def:chunk}
    Let $\Gamma$ be a defining graph such that each label is at least 3. We define a \emph{chunk} of $\Gamma$ to be a connected, full subgraph $\Gamma'$ with no separating edges or vertices, and is maximal (with respect to inclusion) with these properties. We call the corresponding parabolic subgroup a \emph{standard chunk parabolic subgroup}. A \emph{chunk parabolic subgroup} is any conjugate of a standard chunk parabolic subgroup.

    Similarly, a \emph{big chunk} is a maximal connected subgraph with no separating vertices (but which may have separating edges). We define \emph{(standard) big chunk parabolic subgroups} in the obvious analogous way.
\end{definition}

Despite the definition it turns out that, for large-type Artin groups, the big chunk parabolic subgroups are a property of the abstract group, not the chosen defining graph.

\begin{theorem}\label{thm:bigChunkRigidity}\cite[Theorem B, Lemma 5.3]{jones2025jsj}
    Suppose $A_\Gamma$ and $A_\Lambda$ are large-type, one-ended Artin groups, and $\psi: A_\Gamma \rightarrow A_\Lambda$ is an isomorphism. Then $H \leq A_\Gamma$ is a big chunk parabolic subgroup if and only if $\psi(H) \leq A_\Lambda$ is a big chunk parabolic subgroup.

    No two distinct standard big chunk parabolic subgroups of $A_\Gamma$ are conjugate. In particular, the number of big chunks of $\Gamma$ depends only on the isomorphism type of $A_\Gamma$.
\end{theorem}

In light of the theorem, we will say a subgroup $H$ of an abstract large-type one-ended Artin group $A$ is a big chunk parabolic subgroup if and only if it is a the image of a big chunk parabolic subgroup under some (equivalently any) isomorphism $A_\Gamma \cong A$. We will write $\mathcal{BC}(A)$ (or just $\mathcal{BC}$ if the Artin group is clear) for the set of conjugacy classes of chunk parabolic subgroups, and $bc(A) = |\mathcal{BC}(A)|$, which by the theorem is just the number of big chunks of any defining graph for $A$. Of course, the notion of a standard big chunk parabolic subgroup still depends on a choice of defining graph.

Unfortunately there is currently no analogue of Theorem \ref{thm:bigChunkRigidity} for chunk parabolic subgroups. Instead, we must restrict ourselves to the chunk-rigid large-type Artin groups, first introduced in \cite{jones2026vf}, which we now define. Several subclasses of large-type Artin groups have been shown to be chunk-rigid. We conjecture that all large-type Artin groups are chunk-rigid \cite[Conjecture 3.4]{jones2026vf}.

\begin{definition}\label{def:chunkRigid}
    A one-ended Artin group $A_\Gamma$ is said to be \emph{chunk-rigid} if the following hold.

    \begin{enumerate}
        \item Given $\psi: A_\Gamma \rightarrow A_\Lambda$ an isomorphism, $H \leq A_\Gamma$ is a chunk parabolic subgroup if and only if $\psi(H) \leq A_\Lambda$ is a chunk parabolic subgroup.
        \item For each chunk $\Gamma'$ of $\Gamma$, $\Out(A_{\Gamma'})$ is finite, or $\Gamma'$ is an even edge.
    \end{enumerate}

    An Artin group is said to be chunk-rigid if each of the non-cyclic free factors in its Grushko decomposition is chunk-rigid.
\end{definition}

\begin{remark}\label{remark:grushko}
    Recall that an Artin group is infinitely ended if and only if it splits as a free product if and only if $\Gamma$ is disconnected \cite{behrstock2009thick}. As such, an Artin group can be written as a free product of cyclic and one-ended parabolic subgroups, so the condition that non-cyclic free-factors in the Grushko decomposition are chunk-rigid makes sense.
\end{remark}

The first point of Definition \ref{def:chunkRigid} is exactly analogous to the first conclusion of Theorem \ref{thm:bigChunkRigidity}. The second point is because our methods will always reduce questions about $\Out(A_\Gamma)$ to the outer automorphism groups of chunk parabolic subgroups, which ought to be understood by different methods (and indeed, are expected to be finite outside of the exceptional case of a single edge).

\begin{lemma}
    Let $A_\Gamma$ be a large-type Artin group. No two distinct standard  chunk parabolic subgroups of $A_\Gamma$ are conjugate. Indeed, if $A_\Gamma$ is chunk-rigid, then the number of chunks of $\Gamma$ depends only on the isomorphism type of $A_\Gamma$.
\end{lemma}
\begin{proof}
    This is a direct application of \cite[Theorem 4.1]{paris1997parabolic}. 
\end{proof}

Given an abstract chunk-rigid, large-type, one-ended Artin group $A$, we will talk about the chunk parabolic subgroups of $A$ with the obvious meaning. We will write $c(A)$ for the number of chunks of any defining graph for $A$. 

We conclude our discussion of chunks and big chunks by recalling that several subclasses of Artin groups have been shown to be chunk-rigid.

\begin{proposition}\cite{crisp2005automorphisms, blufstein2024homomorphisms}
    Suppose that $A_\Gamma$ is a large-type Artin group where at least one of the following holds: \begin{enumerate}
        \item $\Gamma$ is triangle free;
        \item every label in $\Gamma$ is at least 6.
    \end{enumerate} Then  $A_\Gamma$ is chunk-rigid.
\end{proposition}
\begin{proof}
    See \cite[Proposition 3.5, Proposition 3.6]{jones2026vf} for how to extract this result from the cited papers.
\end{proof}

Given a large-type Artin group $A_\Gamma$, we can define an $A_\Gamma$ tree $T_{Sp}$ which captures all of the spherical splittings of $A_\Gamma$.

\begin{definition}\label{def:maxSp}
    Let $A_\Gamma$ be a large-type, one-ended Artin group. Define $T_{Sp}$ to be the $A_\Gamma$-tree given by the graph-of-groups with: \begin{enumerate}
        \item one vertex for each chunk of $\Gamma$, with the associated parabolic subgroup as the vertex group;
        \item one vertex for each separating edge or vertex contained in at least 2 chunks, with the associated parabolic subgroup as the vertex group;
        \item edges corresponding to inclusions of the corresponding parabolic subgroups.
    \end{enumerate}
\end{definition}

As defined, $T_{Sp}$ may have redundant vertices, but we harmlessly remove them by replacing the two incident edges by a single edge. It is not hard to check that the graph-of-groups that for $T_{Sp}$ is a graph-of-groups for $A_\Gamma$. The underlying graph is a tree, so $T_{Sp}$ has Betti number 0.

Now we recall the deformation space $\mathcal{D}_{Sp}$, introduced in \cite{jones2026vf} to study the outer automorphism groups of chunk-rigid large-type Artin groups.

\begin{definition}\label{def:Dsp}
    Given an abstract, large-type, chunk-rigid, one-ended Artin group $A$, the deformation space $\mathcal{D}_{Sp}^A$ (or $\mathcal{D}_{Sp}$ when there is no danger of confusion) is the deformation space obtained by choosing any isomorphism $\psi: A_\Gamma \rightarrow A$, and taking the $A$-tree induced by the $A_\Gamma$-tree $T_{Sp}$.
\end{definition}

\begin{theorem}\label{canonical}
    The deformation space $\mathcal{D}_{Sp}$ does not depend on any of the apparent choices in the definition, and is canonical, meaning it admits an $\Out(A)$ action.
\end{theorem}

The tree from Definition \ref{def:Dsp} comes from a visual splitting of $A_\Gamma \cong A$, where $\Gamma$ is some defining graph. It turns out that this is true for every tree in $\mathcal{D}_{Sp}$. This is captured by the notion of a $\Gamma$-tree.

\begin{definition}\label{def:gammaTree}
    Let $\Gamma$ be an abstract defining graph. A \emph{$\Gamma$-tree} is an $A_\Gamma$-tree $T$, with a strict fundamental domain $K$ in which every edge and vertex stabiliser is a standard parabolic subgroup of $A_\Gamma$. We say two $\Gamma$-trees $T_1$ and $T_2$ are isomorphic if there is a graph isomorphism between the distinguished fundamental domains which preserves the edge and vertex stabilisers.
\end{definition}

\begin{remark}
    In \cite{jones2026vf} we gave a stronger version of the previous definition. The definition above is useful more broadly, so we prefer it. The results of \cite{jones2026vf} can be recovered using only Definition \ref{def:gammaTree}, see the author's thesis \cite{jones2026thesis}. As such we lose nothing by using this weaker definition.
\end{remark}

\begin{proposition}\cite[Lemma 4.10]{jones2026vf}\label{prop:gammaTree}
    For every $(T, \Omega) \in \mathcal{D}_{Sp}$, there is a large-type defining graph $\Gamma$ and an isomorphism $\psi: A_\Gamma \rightarrow A$ such that $(T, \Omega \circ \psi)$ is a $\Gamma$-tree. In particular, every edge group of $(T, \Omega\circ\psi)$ is a cyclic or dihedral Artin parabolic subgroup of $A_\Gamma$, and every vertex group is either such a parabolic subgroup, or a chunk parabolic subgroup. 
\end{proposition}

One useful consequence of Proposition \ref{prop:gammaTree} is that, for every $A_\Gamma$-tree $T$ which appears in this article, the group $\Out_{0,+}^T(A_\Gamma)$ generated by the bitwists will in fact be generated by the twists.

\begin{lemma}\label{lem:twistsAreEnough}
    Suppose $A_\Gamma$ is a large-type Artin group, and $T$ is a $\Gamma$-tree. Then every bitwist $D_{z,z'}$ with respect to $T$ is a product of two twists and an inner automorphism of $A_\Gamma$. In particular, $\Out^T_{0,+}(A_\Gamma)$ is generated by twists.
\end{lemma}
\begin{proof}
    Take $D_{z,z'}$ an arbitrary bitwist about an edge $e = \{u,v\}$. Without loss of generality we may take this edge in the fundamental domain of $T$ making it a $\Gamma$-tree, so that $e$, $u$, and $v$ each have standard parabolic subgroups as stabilisers. We notice that, by \cite[Theorem 6.3]{paris1997parabolic}, $N_{\Stab{G}{u}}(\Stab{G}{e}) = Z_{\Stab{G}{u}}(\Stab{G}{e}) \cdot \Stab{G}{e}$, where $N_{\Stab{G}{u}}(\Stab{G}{e})$ is the the normaliser of the edge group in the vertex group, and $Z_{\Stab{G}{u}}(\Stab{G}{e})$ is the corresponding centraliser. This means that $z \in N_{\Stab{G}{u}}(\Stab{G}{e})$ induces an inner automorphism on $\Stab{G}{e}$. By definition of a bitwist, $z'$ induces the same automorphism. Up to modifying $D_{z,z'}$ by an inner automorphism (of $A_\Gamma$) we may assume that the induced automorphism on $\Stab{G}{e}$ is trivial, but then $D_{z,z'} = D_{z,1}D_{1,z'}$ as required.
\end{proof}

\begin{remark}
    Lemma \ref{lem:twistsAreEnough} works much more generally than for just large-type Artin groups. We only needed $\Stab{G}{e}$ to meet the hypotheses of \cite[Theorem 6.3]{paris1997parabolic}, which applies to any irreducible Artin group which is not of type $D_{2n}$ (in Dynkin diagram notation).
\end{remark}

We conclude this section by recalling the main result of \cite{jones2026vf}, which we will leverage in this article. Given an abstract, large-type, chunk-rigid, one-ended Artin group $A$, we define $\Out_0(A)$ to be the kernel of the action by conjugation of $\Out(A)$ to the conjugacy classes of chunk parabolic subgroups. Then, one can show that there is a canonical map $$\Out_{0}(A) \rightarrow \prod_{[H] \in \mathcal{C}} \Out(H),$$ where $\mathcal{C}$ is the set of conjugacy classes of chunk parabolic subgroups. We denote the kernel of this map by $\Outc(A)$, and will use this notation throughout the paper.

We now recall the main theorem of \cite{jones2026vf}.

\begin{theorem}\cite{jones2026vf}\label{thm:vf}
    Suppose $A$ is a large-type, chunk-rigid, one-ended Artin group, and is not isomorphic to $\mathbb{Z}$ or a dihedral Artin group. The subgroup $\Outc(A)$ is of finite index in $\Out(A)$. Moreover, $\Outc(A)$ is of type F.
\end{theorem}

In particular, this subgroup $\Outc(A)$ has finite cohomological dimension: it is upper bounded by the cohomological dimension of the classifying space produced in \cite{jones2026vf}, which is obtained via the deformation space $\mathcal{D}_{Sp}$. This upper bound does not, in general, coincide with the cohomological dimension of $\Outc(A)$. In this paper we will produced a refined upper bound on the cohomological dimension of $\Outc(A)$, using a different deformation space which we define in Section \ref{sec:newDeformationSpace}.

\section{Virtually abelian outer automorphism groups}\label{sec:vabelian}

In this section, we classify which large-type Artin groups have virtually abelian outer automorphism groups. The key step, which we will use later, will be to show that if $A$ is an abstract chunk-rigid large-type one-ended Artin group which doesn't split over $\mathbb{Z}$. then $\Out(A)$ is virtually abelian. This happens because, in this case, $\mathcal{D}_{Sp}$ contains a canonical tree.

\begin{proposition}\label{prop:canonicalTree}
    Suppose $A$ is an abstract chunk-rigid large-type one-ended Artin group which doesn't split over $\mathbb{Z}$. 
    Let $\Gamma$ be any defining graph with a fixed isomorphism $A \cong A_\Gamma$. Then the $A$-tree induced by $T_{Sp}$ (see Definition \ref{def:maxSp}) is an $\Out(A)$-invariant tree.
\end{proposition}
\begin{proof}
    Choose an arbitrary isomorphism $A \cong A_\Gamma$. We may suppose that $\Gamma$ does not consist of a single chunk, or the deformation space is a point and the conclusion is trivial. Take $T_{Sp}$ to be the maximal visual splitting of $A_\Gamma$ over spherical parabolic subgroups as in Definition \ref{def:maxSp}. Notice that all of these spherical Artin subgroups must be dihedral Artin groups since $A$ (and hence $A_\Gamma$) doesn't split over $\mathbb{Z}$. 
    
    By construction, the set $\mathcal{E}$ of edge stabilisers in $T_{Sp}$ is the set of conjugates of certain standard dihedral parabolic subgroups of $A_\Gamma$. We claim equality is an admissible equivalence relation in the sense of Definition \ref{def:admissibleEquivalence}. Point (1) is clear. Point (2) follows from the fact that if $H$ and $H'$ are dihedral parabolic subgroups of $A$, then, if $H' \leq H$, we have that $H'$ is a parabolic subgroup of $H$ by Theorem \ref{thm:parabolicsInside} . Since $H$ is a dihedral Artin group, the proper parabolic subgroups of $H$ are cyclic, so it can only be that $H = H'$. Point (3) follows by much the same argument: if $H \in \mathcal{E}$ fixes two points $a$ and $b$ of $T$, then $H$ must fix each edge $e$ on the geodesic $[a,b]$. It follows that $H \leq \Stab{T_{Sp}}{e} \in \mathcal{E}$, but then $H = \Stab{T_{Sp}}{e}$ by the same argument as for point (2).
    
    Now write $T_c$ for the corresponding tree of cylinders as in Definition \ref{def:Tc}. By Theorem \ref{thm:TcInvariant} and Theorem \ref{canonical}, $T_c$ is an $\Out(A_\Gamma)$ invariant $A_\Gamma$-tree. We will show that the tree $T_c$ is equivariantly isometric to $T_{Sp}$. We work with $T_{Sp}$ as it was defined by Definition \ref{def:maxSp}, with some redundant vertices. It will turn out that $T_c$ also has (the same) redundant vertices. Of course, in both cases, the trees in the deformation space are the ones obtained by combining the two edges incident into a redundant vertex into a single edge.

    Recall that by definition the vertices of $T_{Sp}$ are partitioned into two subsets, which we call $W_0$, the vertices whose stabiliser is a chunk parabolic subgroup, and $W_1$, the vertices whose stabiliser is conjugate to the parabolic subgroup associated to a separating edge or vertex. Since stabilisers of vertices in $W_1$ have cyclic centre, and stabilisers of vertices in $W_0$ have no centre, this is a genuine partition. For the same reason, vertices in $W_0$ are uniquely determined by their stabiliser, as the stabiliser of each incident edge to such a vertex must be a proper parabolic subgroup.

    \begin{claim}\label{claim:allDifferentCylinders}
        Every edge incident to a vertex in $W_0$ is in a different cylinder.
    \end{claim}
    \begin{claimproof}
        Indeed, take $v$ to be a vertex of $T$ whose stabiliser is, without loss of generality, a standard chunk parabolic subgroup of $A_\Gamma$. Take $e_1$, $e_2$ to be any two edges incident to $v$, such that $\Stab{T}{e_1} = \Stab{T}{e_2}$. Then, for each $i \in \{1,2\}$, $\Stab{T}{e_i}$ is a parabolic subgroup of $A_\Gamma$ and so, by Theorem \ref{thm:parabolicsInside}, a parabolic subgroup of $\Stab{T}{v}$. They are proper parabolic subgroup as discussed in the previous paragraph, and they must be dihedral Artin subgroups since $A_\Gamma$ does not split over $\mathbb{Z}$. By construction of $T_{Sp}$, each $\Stab{T_{Sp}}{v}$-orbit of edges incident to $v$ has stabilisers conjugate into distinct dihedral standard parabolic subgroups of $A_\Gamma$. No two dihedral standard parabolic subgroups of $A_\Gamma$ are conjugate by Lemma \ref{lem:normalisers}, so it must be that there is $g \in \Stab{T_{Sp}}{v}$ such that $ge_1 = e_2$, and hence $g\Stab{T_{Sp}}{e_1}g^{-1} = \Stab{T_{Sp}}{e_2}$. Again by Lemma \ref{lem:normalisers}, this means that $g \in \Stab{T_{Sp}}{e_1} = \Stab{T_{Sp}}{e_2}$, and hence $e_1 = e_2$.    
    \end{claimproof}
     
    Notice that, in particular, we have shown that every vertex in $W_0$ meets at least two cylinders. By definition, the stabiliser of each vertex in $W_1$ coincides with the stabiliser of each incident edge, which in turn determines a cylinder. Hence we have a map $f: V(T_{Sp}) \rightarrow V(T_{c})$ such that $f(W_i) = V_i$ for $i \in \{0,1\}$, which is bijective on $W_0$ (the vertices in $V_0$ are chosen in bijection with the vertices of $T_{Sp}$ meeting at least two cylinders). It is easy to see that $f$ extends to a surjective simplicial map from $T_{Sp}$ to $T_c$, which we also call $f$. It remains to check that $f|_{W_1}$ is injective. This also follows from Claim \ref{claim:allDifferentCylinders}: if two distinct vertices in $W_1$ had the same stabiliser, then the geodesic between them would pass through a vertex in $W_0$, but this would contradict the previous claim. So $f$ is the required isometry, and it is clear that it is equivariant by construction.
\end{proof}

\begin{theorem}\label{thm:abelianOut}
    Suppose $A$ is an abstract chunk-rigid large-type one-ended Artin group which doesn't split over $\mathbb{Z}$. Then $\Outc(A) \cong \mathbb{Z}^n$. Moreover, if $c(A)$ is the number of chunks of $A$, then $n = c(A) - 1$.
\end{theorem}
\begin{proof}
    Fix an isomorphism $A \cong A_\Gamma$. If $\Gamma$ consists of a single chunk, then by chunk-rigidity $\Out(A)$ is finite and we are done (note that since $A$ doesn't split over $\mathbb{Z}$ it cannot be an even dihedral Artin group). 

    Take $T_{Sp}$ as in Definition \ref{def:maxSp}, which is $\Out(A_\Gamma)$-invariant by Proposition \ref{prop:canonicalTree}. The result now follows by arguments very similar to \cite[Section 4.3]{jones2026vf}. Since $T_{Sp}$ is $\Out(A_\Gamma)$ invariant, the subgroup of $\Out(A_\Gamma)$ generated by the bi-twists with respect to $T_{Sp}$ coincides exactly with $\Outc(A_\Gamma)$. By Lemma \ref{lem:twistsAreEnough}, every bi-twist is contained in the group generated by the twists. Hence, by Theorem \ref{thm:twistSubgroup}, we have that, $$\Outc(A_\Gamma) \cong \Pi_{e \in E} (C_{A_{\iota(e)}}(A_e) \times C_{A_{\tau(e)}}(A_e)) / (\Pi_{v \in V} Z(A_v) \times \Pi_{e \in E} Z(A_e)),$$ where $E$ is the set of edges of $T_{Sp}//A_\Gamma$, each with an arbitrarily chosen origin vertex $\iota(e)$ and terminal vertex and $\tau(e)$.

    Since all of the edge groups are parabolic dihedral Artin subgroups, all of the centralisers are isomorphic to $\mathbb{Z}$, by Lemma \ref{lem:normalisers} and Lemma \ref{lem:centresOfArtin}. Hence, it follows that, $$\Pi_{e \in E} (C_{A_{\iota(e)}}(A_e) \times C_{A_{\tau(e)}}(A_e)) \cong \mathbb{Z}^{2(c(\Gamma) + e(\Gamma) -1)},$$ where $c(\Gamma)$ is the number of chunks of $\Gamma$ and $e(\Gamma)$ is the number of separating edges of $\Gamma$. This is because $T_{Sp}/A_\Gamma$ is a tree, so has $|V(T_c/A_\Gamma)| - 1$ edges, and twice this many oriented edges.
        
    For each edge $e$, we have already seen $Z(A_e)$ coincides with $C_{\iota(e)}(A_e)$, so the $\Pi_{e \in E} Z(A_{e})$ factor contributes a free abelian subgroup of rank $c(\Gamma)+e(\Gamma)-1$ to the divisor group. Since $\Gamma$ has no separating vertices, it is easy to see that each chunk must have at least three vertices so each chunk parabolic subgroup has trivial centre by Lemma \ref{lem:centresOfArtin}. On the other hand, each parabolic subgroup coming from a separating edge has cyclic centre. So the $\Pi_{v \in V} Z(A_{v})$ factor contributes a free abelian subgroup of rank $e(\Gamma)$ to the divisor group. One easily checks that the divisor is a direct factor, so it follows that $\Outc(A_\Gamma)$ is free abelian of rank $$2(c(\Gamma)+e(\Gamma)-1)-(c(\Gamma)+e(\Gamma)-1)-e(\Gamma) = c(\Gamma)-1 = C(A) - 1,$$ completing the proof.  
\end{proof}

In fact, after excluding some exceptional cases, the converse is also true: if $A_\Gamma$ is a large-type Artin group and $\Gamma$ has a separating vertex, then $\Out(A_\Gamma)$ has a free subgroup (and, in particular, is not virtually abelian). We begin with the following lemma, which allows us to find free subgroups in $\Out(A_\Gamma)$.

\begin{lemma}\label{lem:lemmaFreeOut}
    Suppose $A$ is an abstract large-type Artin group which splits over $\mathbb{Z}$. Suppose further that $A \cong A_\Gamma$, and $\Gamma$ has a separating vertex of valence at least 3. Then $\Out(A)$ contains a copy of the free group on two generators.
\end{lemma}
\begin{proof}
    Choose an isomorphism $A \cong A_\Gamma$, and $v \in V(\Gamma)$ a separating vertex of valence at least 3. Then choose $T$ to be the $A_\Gamma$ tree associated to a visual splitting as an amalgamated product over the subgroup generated by $v$. Let $A_{\Gamma'}$ be one of the factors in this splitting, such that $v$ has valence at least 2 in $\Gamma'$ (this is possible since $v$ has valence at least 3 in $\Gamma$). We show that $F_2 \leq \Out^T(A_\Gamma) \leq \Out(A_\Gamma)$. Indeed, we can consider $\mathcal{T}$ to be the subgroup generated by twists, and see that it contains a copy of $C_{A_{\Gamma'}}(v)$ by Theorem \ref{thm:twistSubgroup} (since the quotient in the statement of the theorem is diagonal, a copy of the centraliser survives). The result follows by Lemma \ref{lem:centralisers}, which says $C_{A_{\Gamma'}}(v)$ is a direct product of $\mathbb{Z}$ and a non-abelian free group.
\end{proof}

By combining Theorem \ref{thm:abelianOut} and Lemma \ref{lem:lemmaFreeOut}, we obtain a complete characterisation of which  large-type, chunk-rigid Artin groups have virtually abelian outer automorphism groups. We do not need to assume one-endedness here.

\begin{theorem}\label{thm:abelianClassification}
    Suppose $A_\Gamma$ is a large-type, chunk-rigid Artin group. Then if $\Gamma$ is connected and either\begin{enumerate}
        \item $\Gamma$ has no separating vertices, or,
        \item\label{item:line} $\Gamma$ is a line, where every edge not terminating in a leaf has an even label,
    \end{enumerate} then $\Out(A_\Gamma)$ is virtually abelian. Otherwise, $\Out(A_\Gamma)$ contains a non-abelian free subgroup.
\end{theorem}
\begin{proof}
    First, suppose that $\Gamma$ is not connected. If $\Gamma$ contains no edges, then $A_\Gamma$ is non-abelian and free, and $\Out(A_\Gamma)$ contains a non-abelian free subgroup. Otherwise, $A_\Gamma$ splits as a free product $A_\Lambda * H$, where $\Lambda$ contains an edge and so $A_\Lambda$ contains a non-abelian free subgroup. It follows by applying Theorem \ref{thm:twistSubgroup} to this splitting that $\Out(A_\Gamma)$ contains a non-abelian free subgroup. Henceforth, we assume that $\Gamma$ is connected.

    If $\Gamma$ has only two vertices, the result follows from \cite{gilbert2000tree} (see \cite[Lemma 2.8]{jones2026vf}). If $\Gamma$ has no separating vertices, or a separating vertex of valence 3, then we are done by Theorem \ref{thm:abelianOut} and Lemma \ref{lem:lemmaFreeOut} respectively. Hence, we only need to consider the cases where $\Gamma$ is a line.

    Suppose $\Gamma$ has an internal edge with an odd label. Then by performing a twist move along that edge, as described by \cite{brady2002rigidity}, we can create a graph $\Lambda$ such that $A_\Gamma \cong A_\Lambda$ and $\Lambda$ has a valence 3 separating vertex. Again, we are done by Lemma \ref{lem:lemmaFreeOut}.

    The only case that remains is where $\Gamma$ is as described by Case \ref{item:line}. In this case, take $T$ to be the Bass-Serre tree of the obvious visual splitting, with one vertex for each edge of $\Gamma$ and one edge for each separating vertex of $\Gamma$ (this is just $T_{Sp}$ with the redundant vertices removed). The tree $T$ is evidently a reduced tree in $\mathcal{D}_{Sp}$.
    
    In fact, it is the only reduced tree. To see this, recall that, by Theorem \ref{thm:slideMoves}, any two reduced trees in $\mathcal{D}_{Sp}$ must differ by slide moves. By Definition \ref{def:slideMoves}, it is apparent that to perform a slide move we must have two edges of $T$ in different orbits, sharing a vertex, such that the stabiliser of one includes into the stabiliser of the other. This does not occur. For each separating vertex $a \in V(\Gamma)$, take $e_a$ to be the edge in the obvious fundamental domain such that $\Stab{T}{e_a} = A_a$. By construction, $$\{e_a \mid \text{$a$ separates $\Gamma$}\}$$ is a set of representatives for the edge orbits, and for each $a$, $\Stab{T}{ge_a} = gA_ag^{-1}$. It follows (for instance by looking at the abelianisation, using the fact that the labels on internal edges are even) that if $a \neq b$ then we do not have $\Stab{T}{ge_a} \leq \Stab{T}{he_b}$ for any $g$ and $h$.

    Clearly the action of $\Out(A_\Gamma)$ on $\mathcal{D}_{Sp}$ permutes the reduced trees. So $\Out(A_\Gamma) = \Out^T(A_\Gamma)$. It follows that $\Out(A_\Gamma)$ is virtually the subgroup generated by twists with respect to $T$, but this group is virtually abelian (all of the centralisers in the description given by Theorem \ref{thm:twistSubgroup} are abelian). 
\end{proof}

In Section \ref{sec:titsAlternative}, we will prove an analogue of Theorem \ref{thm:abelianClassification} for subgroups of $\Out(A_\Gamma)$, albeit with a weaker conclusion.

\section{A deformation space of cyclic visual splittings}\label{sec:newDeformationSpace}

The goal of this section is to introduce a new deformation space which we will use to calculate the virtual cohomological dimension of $\Out(A_\Gamma)$ where $A_\Gamma$ is a large-type, chunk-rigid, one-ended Artin group, which is not isomorphic to $\mathbb{Z}$ or a dihedral Artin group. From here, fix $A$ to be an (abstract) large-type, chunk-rigid, one-ended Artin group. Let $\mathcal{D}_{Sp}$ be the deformation space of spherical visual splittings introduced in Definition \ref{def:Dsp}.

From the deformation space, one can extract an upper bound on the VCD of $\Out(A)$ by Proposition \ref{prop:vcdbrown}. However, this upper bound will not in general coincide with the lower bound we shall produce later. To rectify this issue, we must consider a different deformation space.

Take $T \in \mathcal{D}_{Sp}$ to be an $A$-tree. Write $F(T)$ for the $A$-tree obtained by collapsing all of the edges of $T$ with non-cyclic stabiliser. Of course these collapses are not in general elementary, so the deformation space will change. 

One can see $F$ as a map $\mathcal{D}_{Sp} \rightarrow \mathcal{U}$, where $\mathcal{U}$ is the simplicial realisation of the set of all $A$-trees (as ever, up to equivariant isometry), partially ordered by elementary collapse (i.e. it is the disjoint union of all deformation spaces). We will show that the deformation space associated to $F(T)$ does not depend on the choice of representative $T$.

\begin{lemma}
    Let $T \in \mathcal{D}_{Sp}$ be a $A$-tree, and let $T'$ be an elementary collapse of $T$ obtained by collapsing an edge $\{u,v\}$ with $\Stab{T}{u} \leq \Stab{T}{v}$. Then either $F(T) = F(T')$, or $F(T')$ is an elementary collapse of $F(T)$.
\end{lemma}
\begin{proof}
    Given a $Y \subseteq T$, we (abusively) write $F(Y)$ for the image of $Y$ under the collapse from $T$ to $F(T)$.

    Suppose that $F(T) \neq F(T')$. Then it must be that $F(\{u,v\})$ is an edge of $F(T)$. Clearly, collapsing this orbit of edges results in $F(T')$. Thus it suffices to prove that $\Stab{F(T)}{F(u)} \leq \Stab{F(T)}{F(v)}$, and that $F(u)$ and $F(v)$ are in different $A$-orbits.

    For any vertex $w$ of $T$, clearly $\Stab{T}{w} \leq \Stab{F(T)}{F(w)}$. We claim that $\Stab{T}{u} = \Stab{F(T)}{F(u)}$. Indeed, since $\{u,v\}$ was not collapsed in $F(T)$, it must be that $\Stab{T}{\{u,v\}}$ is cyclic. Since $\Stab{T}{u} \leq \Stab{T}{v}$, we therefore have that $\Stab{T}{u} = \Stab{T}{\{u,v\}}$ is cyclic. It follows that every edge incident to $u$ in $T$ has cyclic stabiliser, and therefore is not collapsed. By equivariance of collapsing maps, one sees that  $\Stab{T}{u} = \Stab{F(T)}{F(u)}$: if some $g \in A$ fixed $F(u)$ then it would fix $F^{-1}(F(U))$ setwise, but this is just $\{u\}$. Now, we see that, $$\Stab{F(T)}{F(u)} = \Stab{T}{u} \leq \Stab{T}{v} \leq \Stab{T}{F(v)},$$ as required.

    Suppose that $F(v) = gF(u)$ for some $g \in A$. Then, by the equivariance of the collapsing map $F$, it follows that $F(v) = F(gu)$. This means that there is a path $\gamma$ from $v$ to $gu$ in $T$, passing only through edges which are collapsed. Now consider the projection $p: T \rightarrow T/A$. Since $\mathcal{D}_{Sp}$ has Betti number 0, $T/A$ is a tree, so $p(\gamma)$ passes through $p(\{u,v\})$. This means that $\gamma$ passes through an edge in $T$ in the orbit of $\{u,v\}$. However all such edges have cyclic stabilisers and are not collapsed by $F$, which is a contradiction. This completes the proof.
\end{proof}

In other words, the previous lemma shows that $F: \mathcal{D} \rightarrow \mathcal{U}$ is a simplicial map. In particular its image is connected, so contained in a single deformation space. It is easy to check that the map $F$ is $\Out(A)$-equivariant since the property of being (non-)cyclic is invariant under automorphisms.

We write $\mathcal{D}_{Z}$ for the deformation space containing the image of $F$. This deformation space is closely related to (but not quite the same as) the deformation space of JSJ decompositions, $\mathcal{D}_{JSJ}$, as described in \cite{jones2025jsj}. One can obtain a tree in $\mathcal{D}_{Z}$ from the JSJ decomposition given in that paper by collapsing each loop edge corresponding to a toral leaf and each edge terminating in a red vertex corresponding to a braided even leaf. The deformation space $\mathcal{D}_Z$ was previously considered in \cite{jones2026combination}, but in a more general setting where it was not necessarily invariant under the automorphism group. 

\begin{lemma}\label{lem:Fsurj}
    The map $F: \mathcal{D}_{Sp} \rightarrow \mathcal{D}_Z$ is surjective. Moreover, given a tree $T \in \mathcal{D}_Z$ and vertex $v$ of $T$ such that $H := \Stab{T}{v}$ is a big chunk parabolic subgroup, then for each $H$-tree $T'_H \in \mathcal{D}_{Sp}^H$, we may find $T' \in \mathcal{D}_{Sp}$ such that $F(T') = T$ and the preimage of $v$ in $T'$, viewed as a $H$-tree is equivaraiantly isomorphic to $T'_H$.
\end{lemma}
\begin{proof}
    Fix $T \in \mathcal{D}_Z$. By construction it is clear that the maximal elliptic subgroups for any tree in $\mathcal{D}_Z$ are the big chunk parabolic subgroups (recall that this makes sense without specifying an Artin generating set by Theorem \ref{thm:bigChunkRigidity}). To prove the result, it suffices to show that for every big chunk parabolic subgroup $H \leq A$, we can find a splitting of $H$ where the maximal elliptic subgroups are the chunk parabolic subgroups, such that this splitting extends to a splitting of $A$ which is compatible with $T$.

    To this end, take $v \in T$ an arbitrary vertex stabilised by a big chunk parabolic subgroup $H$. Choose an arbitrary $H$-tree $S \in \mathcal{D}_{Sp}^H$. We will show that, for any edge $e = \{u,v\}$ of $T$, $\Stab{T}{e} \leq H$ acts elliptically on $S$. Choose an arbitrary isomorphism $\psi: A \cong A_\Gamma$. Notice that $\psi(\Stab{T}{e})$ is a cyclic parabolic subgroup of $A_\Gamma$, and hence, by Theorem \ref{thm:parabolicsInside}, $\psi(\Stab{T}{e})$ is a parabolic subgroup of the image of $\psi(H)$. On the other hand, by Proposition \ref{prop:gammaTree}, $S$ has the structure of a $\Lambda$-tree, for some $A_\Lambda \cong H$. For large-type Artin groups not splitting over $\mathbb{Z}$, Vaskou characterised cyclic parabolic subgroups algebraically \cite[Theorem F]{vaskou2022isomorphism}. It follows that (the image of) $\Stab{T}{e}$ is also a parabolic subgroup of $A_\Lambda$. By Definition \ref{def:gammaTree}, $\Stab{T}{e}$ is elliptic in $S$. 

    Thus we can extend $T$ to a splitting $T'$ of $A$ where the maximal elliptic subgroups are the chunk parabolic subgroups, meaning that $T' \in \mathcal{D}_{Sp}$. By construction, $F(T') = T$. The second part of the statement follows since the choice of $S$ was arbitrary.
\end{proof}

\begin{lemma}
    The deformation space $\mathcal{D}_{Z}$ has Betti number 0. If $A$ splits over $\mathbb{Z}$, then it is is non-ascending.
\end{lemma}
\begin{proof}
    We begin by noting that $\mathcal{D}_{Sp}$ has Betti number 0. Take $T$ to be any $A$-tree in $\mathcal{D}_{Sp}$. Since $F(T)$ is a collapse of $T$ it is clear that it also has Betti number 0.

    Suppose now that $A$ splits over $\mathbb{Z}$. To check that $\mathcal{D}_Z$ is non-ascending, it suffices to check that it is irreducible by Lemma \ref{lem:sufficientForNonAscending}. This follows by an easy ping-pong argument on any edge of a tree in $\mathcal{D}_Z$, and such an edge exists by assumption that $A$ splits over $\mathbb{Z}$.
\end{proof}

As such, we will restrict our attention to the subcomplex of surviving $A$-trees, which we denote by $\mathcal{F}_{Z}$. 

\begin{lemma}\label{lem:FsurjSurviving}
    The map $F$ restricts to a surjection between the surviving subcomplexes, that is $F(\mathcal{F}_{Sp}) = \mathcal{F}_Z$. 
\end{lemma}
\begin{proof}
    It is clear that the image of any surviving tree is surviving, so we only have to show that $\mathcal{F}_Z \subset F(\mathcal{F}_{Sp})$. To this end take $T \in \mathcal{F}_Z$. By Lemma \ref{lem:Fsurj}, we may find $T' \in \mathcal{D}_{Sp}$ such that $F(T') = T$. By collapsing edges with non-cyclic stabiliser if necessary, we may assume that no edge of $T'$ with non-cyclic stabiliser is collapsible. It follows that all such edges are surviving. If $e$ is an edge of $T'$ with cyclic stabiliser then $F(e)$ is a surviving edge of $T$. We may choose any sequence of elementary collapses of $T$ to a reduced tree such that $e$ survives, and observe that these lift to collapses of $T'$. This is because any collapse of such an edge involves a vertex of $T$ with cyclic stabiliser, whose preimage in $T'$ is a single vertex with the same stabiliser (as argued in the third paragraph of Lemma \ref{lem:Fsurj}).  One easily checks that applying this lifted sequence of elementary collapses to $T'$ results in a reduced tree where $e$ survives.
\end{proof}

It follows that trees in $\mathcal{F}_{Z}$ inherent the $\Gamma$-tree structure established for trees in $\mathcal{F}_{Sp}$ in Proposition \ref{prop:gammaTree}.

\begin{lemma}\label{lem:ZGammaTree}
    For every $A$-tree $(T, \Omega)$ in $\mathcal{F}_{Z}$ there is a defining graph $\Gamma$ and an isomorphism $\psi: A_\Gamma \rightarrow A$ such that $(T, \Omega\psi)$ is a $\Gamma$-tree.
\end{lemma}
\begin{proof}
    This follows from Proposition \ref{prop:gammaTree}, Lemma \ref{lem:FsurjSurviving}, and the easily checked fact that any collapse (not necessarily elementary) of a $\Gamma$-tree is a $\Gamma$-tree.
\end{proof}

\section{Point stabilisers}\label{sec:pointStabs}

In this section, we will establish the cohomological dimension of the point stabilisers in $\mathcal{F}_{Z}$ of the action of the group $\Outc(A)$. Recall that this subgroup of $\Out(A)$, introduced in Section \ref{sec:preliminariesOut}, was defined to act trivially on the set up conjugacy classes of chunk parabolic subgroups, and induce the trivial outer automorphism on each of those chunks.

Let $T$ be an $A$-tree in $\mathcal{F}_{Z}$, fixed for the rest of the section. We write $\Outc^T(A)$ for the point stabiliser of $T$ under the action of $\Outc(A)$. We begin with a simple observation pertaining to the action of $\Outc^T(A) \leq \Out^T(A)$ on $T/A$ discussed at the start of Section \ref{sec:treepreserve}.

\begin{lemma}\label{lem:graphtrivial}
    The subgroup $\Outc^T(A)$ acts trivially on $T/A$.
\end{lemma}
\begin{proof}
    Since $T/A$ is a finite tree, we only have to check that $\Outc^T(A)$ fixes the leaves of $T/A$. Every vertex group of a leaf in $T/A$ is a big chunk parabolic subgroup of $A$. Now recall that, by definition, $\Outc^T(A)$ fixes every chunk parabolic subgroup up to conjugation. It is easy to see that each chunk parabolic subgroup is contained in a unique big chunk parabolic subgroup, so it must also be that the big chunk parabolic subgroups are fixed up to conjugation. Thus the induced action on the leaves of $T/A$, and thus on $T/A$, is trivial.
\end{proof}

In other words, Lemma \ref{lem:graphtrivial} states that $\Outc^T(A) \leq \Out_0^T(A)$, where the latter is the first step in the filtration of $\Out^T(A)$ described by Section \ref{sec:treepreserve}. Recall that there is a map $$\rho: \Out_0^T(A) \rightarrow \prod_{[H] \in \mathcal{BC}} \Out(H),$$ where the image of an automorphism in each factor is the induced automorphism on the corresponding big chunk parabolic subgroup. We will now use the restriction of $\rho$ to $\Outc^T(A)$ to study this subgroup.

\begin{lemma}\label{lem:kerContain}
    We have a containment $\ker(\rho) \leq \Outc^T(A)$.
\end{lemma}
\begin{proof}
    Suppose that $[\phi] \in \ker(\rho)$, and $H' \leq A$ is an arbitrary chunk parabolic subgroup. We now take $[H] \in \mathcal{BC}$ such that $H' \leq H$. Since $[\phi] \in \ker(\rho)$, we may suppose without loss of generality, by choosing an appropriate representative, that $\phi$ fixes $H$ pointwise. It follows that $\phi$ must fix $H'$ pointwise. Hence each automorphism in $[\phi]$ preserves $[H']$, and induces the trivial outer automorphism on $H'$. By definition we have $[\phi] \in \Outc^T(A)$.
\end{proof}

Recall that $\ker(\rho)$ is the subgroup denoted $\Out_{0,+}^T(A)$ in Section \ref{sec:treepreserve}, and is easily understood by Theorem \ref{thm:twistSubgroup}.

\begin{lemma}\label{lem:kerrho}
    The group $\Out_{0,+}^T(A)$ is a direct product of (possibly cyclic) free groups.
    
    Let $K \subseteq T$ be a strict fundamental domain. Now let $z: V(K) \rightarrow \{0,1\}$ be the indicator function such that $z(v) = 1$ if and only if $\Stab{T}{v}$ has centre, and $i: V(K) \rightarrow \{0,1\}$ be the indicator function such that $i(v) = 1$ if and only if $\Stab{T}{v}$ is non-cyclic. Then, $$\cd(\Out^T_{0,+}(A)) = \sum_{\{u, v\} \in E(K)} (1+i(v)+i(u)) - \sum_{v \in V(K)} z(v).$$ 
\end{lemma}
\begin{proof}
    Since, by Lemma \ref{lem:twistsAreEnough} and Lemma \ref{lem:ZGammaTree}, $\Out_{0,+}^T(A)$ is the subgroup generated by the twists, we can describe it using Theorem \ref{thm:twistSubgroup}. It will turn out to be a direct product of (possibly cyclic) free groups. In particular it has finite cohomological dimesnion, which we compute. 

    Since $K$ is a strict fundamental domain, and so $T$ is of Betti number 0, we may conflate $K$ and the quotient graph-of-groups decomposition. We write, \begin{align*}
        G &= \Pi_{\{u,v\} \in E} C_{\Stab{T}{v}}(\Stab{T}{\{u,v\}}) \times C_{\Stab{T}{v}}(\Stab{T}{\{u,v\}}),\\
        H_e &= \Pi_{e \in E} Z(\Stab{T}{\{u,v\}}),\\
        H_v &= \Pi_{v \in V} Z(\Stab{T}{v}),
    \end{align*} so, by Theorem \ref{thm:twistSubgroup}, we have that, $$\Out_{0,+}^T(A) = G/(H_e \times H_v),$$ where all of the embeddings are diagonal. We first consider $G/H_e$, then $(G/H_e)/H_v \cong G/(H_e \times H_v)$.

    For the first quotient it is enough to see that the $G$ is a direct product $\sum_{\{u,v\} \in E(K)} 2+i(u)+i(v)$ free groups, since $C_{\Stab{T}{v}}(\Stab{T}{\{u,v\}})$ is cyclic if $\Stab{T}{v} \cong \mathbb{Z}$, and is isomorphic to $\mathbb{Z} \times F$ otherwise by Lemma \ref{lem:centralisers} and Lemma \ref{lem:ZGammaTree}. The quotient by $H_e$ amounts to identifying the two copies of $\mathbb{Z}$, representing the inclusion of the edge stabiliser into each factor, so $G/H_e$ is still a direct product of free groups (we have just killed a direct factor of the centre), and the total cohomological dimension of $G/H_e$ is $\sum_{\{u,v\} \in E(K)} 1+i(u)+i(v)$.

    For the second quotient $(G/H_e)/H_v$, notice firstly that the $Z(\Stab{T}{v})$ is trivial or cyclic for each $v$. Naturally we restrict to the cases where the centre is non-trivial, and there are two such cases.
    
    The first case is that $\Stab{T}{v}$ is cyclic. In this case, the quotient by $Z(\Stab{T}{v})$ amounts to identifying copies of $Z(\Stab{T}{v})$, which are central in their centralisers so central in $G$, and thus $G/H_e$. Thus we quotient the product of free groups $G/H_e$ by a central copy of $\mathbb{Z}$, resulting in a cohomological dimension drop of $1$ for each such vertex.

    The second case is that $\Stab{T}{v}$ is non-cyclic, in which case it is a dihedral Artin group by Lemma \ref{lem:centresOfArtin}. In this case, however, it is well known that $C_{\Stab{T}{v}}(\Stab{T}{\{u,v\}}) \cong \mathbb{Z}^2$ is abelian (see for example \cite[Corollary 34]{cumplido2023centraliser}), with the centre as a direct factor. Hence, as before, the quotient by $Z(\Stab{T}{v})$ is a quotient of $G/H_e$ by a central copy of $\mathbb{Z}$, again resulting in a cohomological dimension drop of $1$ for each such vertex.

    Hence the cohomological dimension of $\Out_{0,+}^T(A) \cong (G/H_e)/H_v$ is equal to $\sum_{\{u, v\} \in E(K)} (1+i(v)+i(u)) - \sum_{v \in V(K)} z(v)$, as required. 
\end{proof}

However the image of $\rho|_{\Outc(A)}$ is non-trivial: although $\Outc^T(A)$ acts on the chunk parabolic subgroups trivially by definition, it can induce non-trivial outer automorphisms on the big chunk parabolic subgroups. In the following lemma we understand the image. Recall that $\mathcal{BC}$ is the set of conjugacy classes of big chunk parabolic subgroups of $A$, and we write $\mathcal{DC}$ for the set of conjugacy classes of dihedral chunk parabolic subgroups of $A$.

\begin{lemma}
    We have that, $$\rho(\Outc^T(A)) = \prod_{[H] \in \mathcal{BC} \setminus \mathcal{DC}}\Outc(H).$$

    In particular, we have $$\cd(\rho(\Outc^T(A))) = c(A) - bc(A),$$ where  $c(A)$ is the number of chunks of $A$, and $bc(A)$ is the number of big chunks of $A$.
\end{lemma}
\begin{proof}
    We begin with the first statement. It is clear from the definitions that the containment $\rho(\Outc^T(A)) \leq \prod_{[H] \in \mathcal{BC}}\Outc(H)$ holds. We notice that every dihedral big chunk parabolic subgroup of $A$ is also a chunk parabolic subgroup, and $\Outc^T(A)$ acts trivially on chunks by assumption, hence we conclude $\rho(\Outc^T(A)) \leq \prod_{[H] \in \mathcal{BC} \setminus \mathcal{DC}}\Outc(H)$.
    
    Now we focus on the other inclusion. In particular, we will show that, for each $H \in \mathcal{BC} \setminus \mathcal{DC}$,  $$\Outc(H) \times \prod_{[H] \neq [H'] \in \mathcal{BC}} \{1\} \leq \rho(\Outc^T(A)).$$ To this end, fix $H \in \mathcal{BC} \setminus \mathcal{DC}$.

    Since $H$ does not split freely or over $\mathbb{Z}$, it must fix a (unique) point on the tree $T$, since otherwise restricting to the action of $H$ would give rise to a splitting over a subgroup of $\mathbb{Z}$.  Write $v_H$ for this point. We now consider the map $F: \mathcal{D}_{Sp} \rightarrow \mathcal{F}_Z$ from Section \ref{sec:newDeformationSpace}. We will now use Lemma \ref{lem:Fsurj} to find $T' \in F^{-1}(T)$. Abusively writing $F: T' \rightarrow T$ for the collapsing map, we are interested in the subtree $T'_H := F^{-1}(v_H) \subseteq T'$. By the second part of the statement of Lemma \ref{lem:Fsurj}, we may take $T'_H$, viewed as an $H$-tree, to be equivariantly isometric to the $\Out(H)$-invariant tree $T_{Sp} \in \mathcal{D}_{Sp}^H$.

    The result now follows because $\Outc(H)$ is generated by Dehn twists which can be realised on $T'_H$ since the latter is $\Out(H)$ invariant. Such a Dehn twist $\tau$ can be extended to an element $\tau' \in \Outc^{T'}(A)$ since Dehn twists are defined locally. We claim that $\tau'$ acts trivially on each other big chunk parabolic subgroup. Indeed, if $K$ is a big chunk parabolic subgroup of $A$ not conjugate to $H$, then, by the argument from the beginning of the proof, it fixes a vertex $v_{K}$ of $T$, and leaves the subtree $F^{-1}(v_K) \subseteq T'$ invariant. This subtree is disjoint from the orbit of $T_H'$ since $v_K$ and $v_H$ are in different orbits. It follows that $\tau'$ acts by conjugation on $K$, and thus the induced outer automorphism is trivial.
    
    Since $F$ is $\Out(A)$-equivariant, we have that $\Outc^{T'}(A) \leq \Outc^T(A)$. Hence we have $\tau' \in \Outc^T(A)$. This completes the proof that $$\Outc(H) \times \prod_{[H] \neq [H'] \in \mathcal{BC}} \{1\} \leq \Outc^T(A),$$ and thus the proof of the first statement of the lemma.

    The second statement now follows from Theorem \ref{thm:abelianOut}. We see that $\Pi_{[H] \in \mathcal{BC} \setminus \mathcal{DC}}(\Out_c(H))$ is a direct product of free abelian groups, so is free abelian. We calculate that \begin{align*}
        \cd(\rho(\Outc(A))) &= \sum_{[H] \in \mathcal{BC} \setminus \mathcal{DC}} \cd(\Outc(H))\\
        &= \sum_{[H] \in \mathcal{BC} \setminus \mathcal{DC}} c(H) - 1 \\
        &= c(A) - d(A) - (bc(A) - d(A))\\
        &= c(A) - bc(A),
    \end{align*} where for the penultimate equality we use that every chunk of a graph is contained in a unique big chunk.
\end{proof}

We now have all we need to understand the cohomological dimension of the subgroup $\Outc^T(A)$.

\begin{proposition}\label{prop:vcdStabs}
    Let $K$, $z$, $i$, $c$ and $bc$ be as above. Then, $$\cd(\Outc^T(A)) = c(\Gamma) - bc(\Gamma) + \sum_{\{u, v\} \in E(K)} (1+i(v)+i(u)) - \sum_{v \in V(K)} z(v).$$
\end{proposition}
\begin{proof}
    This is a straightforward application of Theorem \ref{thm:sescd} to the short exact sequence induced by $\rho|_{\Outc(A)}$. The only thing left to check is that $H^n(\ker(\rho|_{\Outc(A)})), \mathbb{Z}\ker(\rho|_{\Outc(A)}))$ is $\mathbb{Z}$-free, where $n = CD_{\mathbb{Z}}(\ker(\rho|_{\Outc(A)}))$. Recall that, by Lemma \ref{lem:kerContain}, $\ker(\rho|_{\Outc(A)}) = \ker(\rho) = \Out^T_{0,+}(A)$, and the latter is isomorphic to a direct product of free groups by Lemma \ref{lem:kerrho}.

    Hence, let $G = \Pi_{i=1}^n F_i$ be a direct product of finitely generated free groups $F_i$, where $F_i$ has rank $k_i$. The remainder of the proof is dedicated to showing that $H^{*}(G, \mathbb{Z}G)$ is free for all values of ${*}$, which is clearly sufficient. We notice that $G$ is the right-angled Artin group on the graph $\Gamma$ which is the complete $n$-partite graph $K_{k_1, \dots k_n}$. By the main theorem of \cite{jensen2005cohomology}, the desired cohomology group is a direct sum of (reduced) simplicial cohomology groups of links of simplices in $\hat{\Gamma}$, the flag complex with $\Gamma$ as its 1-skeleton. These links are themselves the flagifications of complete $k$-partite graphs. It remains to observe that if $\Lambda$ is a complete $k$-partite graph for $k \geq 2$, then $\hat{\Lambda}$ is homotopy equivalent to a wedge of spheres. In particular, its simplicial cohomology groups are free abelian in every dimension. 
\end{proof}

\section{Computing the VCD}\label{sec:computing}

In this section, we will use Proposition \ref{prop:vcdbrown}, applied to $\mathcal{F}_Z$, to compute the virtual cohomological dimension of $\Out(A)$ where $A$ is a large-type, chunk-rigid, one-ended Artin group. In order to control the upper bound, it will be important to control the VCD of the stabilisers of higher dimensional simplices in the deformation space. We introduce the following notion to that end.

\begin{definition}\label{def:properCollapse}
    Let $T$ be a $G$-tree. We say that that an elementary collapse of an edge $\{u,v\}$ is \emph{proper} if $\Stab{T}{u} \neq \Stab{T}{v}$.
\end{definition}

\begin{lemma}\label{lem:noSurvivingMaximalEdges}
    Suppose $\mathcal{D}$ is a deformation space of trees with Betti number 0. Suppose that $T \in \mathcal{D}$ is a surviving $G$-tree, with an edge $e = \{u,v\}$ such that $\Stab{T}{u} = \Stab{T}{e}$. Then $\Stab{T}{u}$ is not a maximal elliptic subgroup.
\end{lemma}
\begin{proof}
    Since $e$ is surviving, we may find a composition of elementary collapses $\varphi: T \rightarrow T'$, where $T'$ is reduced and $\varphi(e)$ is an edge. Since $T'$ is reduced so $\varphi(e)$ is not collapsible, hence we have a strict containment $\Stab{T'}{\varphi(u)} > \Stab{T'}{\varphi(e)}$, as $T'$ has Betti number 0, so it must be that the endpoints of $\varphi(e)$ are in distinct orbits. However, elementary collapses do not change the stabilisers of edges which are not collapsed, so we have that $\Stab{T'}{\varphi(e)} = \Stab{T}{e} = \Stab{T}{u}$, showing that, indeed, the latter is not maximal among elliptic subgroups.
\end{proof}

The following proposition motivates our interest in proper elementary collapses.

\begin{proposition}\label{prop:sequenceOfProperCollapses}
    Suppose $\mathcal{D}$ is a deformation space of cocompact $G$-trees with Betti number 0. Suppose $T \in \mathcal{D}$ is a surviving $G$-tree. Then $T$ admits a sequence of proper elementary collapses to a reduced $G$-tree. 
\end{proposition}
\begin{proof}
    Since $G$-trees in $T$ are cocompact, each has a finite number of orbits of edges. Since, by Theorem \ref{thm:slideMoves}, reduced trees differ by slide moves, all reduced trees have the same number of edges. We prove the proposition by induction on the difference between the number of orbits of edges in $T$ and in a reduced tree. In the base case, $T$ is reduced and there is nothing to prove. To complete the inductive step, we only have to show that a surviving $G$-tree $T$ which is not reduced admits a proper elementary collapse. 

    Since $T$ is not reduced, there is an edge $e$ with $u$ as an endpoint such that $\Stab{T}{u} = \Stab{T}{e}$. Them by Lemma \ref{lem:noSurvivingMaximalEdges}, there is a strict containment $\Stab{T}{u} < H$ where $H$ is an elliptic subgroup. Let $v$ be a vertex of $T$ fixed by $H$. Then somewhere on the geodesic $[u,v]$ there is an edge $\{u',v'\}$ such that $\Stab{T}{u'} < \Stab{T}{v'}$. Since $T$ has Betti number 0, it cannot be that $u'$ and $v'$ are in the same orbit. So this edge is collapsible, and the collapse is clearly proper.
\end{proof}

The next lemma is the essential point which allows us to control the virtual cohomological dimension. We show that, in our setting, a proper elementary collapse results in a \emph{strict} increase in virtual cohomological dimension. This will eventually allow us to concentrate all of the VCD into the point stabilisers of reduced trees in the deformation space.

\begin{lemma}\label{lem:vcdUnderProperCollapse}
    Suppose $T, T' \in \mathcal{F}_{Z}$ are $A$-trees and $\varphi: T \rightarrow T'$ is a proper elementary collapse. Then $\vcd(\Out^T(A)) < \vcd(\Out^{T'}(A))$.
\end{lemma}
\begin{proof}
    Throughout we write $\overline{s}$ for the image of an edge or vertex $s$ of $T$ under the collapsing map. Let $\{u,v\}$ be the edge of $T$ which is collapsed, where $\Stab{T}{u} < \Stab{T}{v}$ is a proper containment by assumption. In particular, this means that $\Stab{T}{u}$ is infinite cyclic.
    
    We will now apply the formula from Proposition \ref{prop:vcdStabs}, to compute $\vcd(\Out^T(A)) - \vcd(\Out^{T'}(A))$. Let $K$ be a strict fundamental domain of $T$, without loss of generality containing the edge $\{u,v\}$, and $K'$ be its image in $T'$. Notice that the collapse map induces a stabiliser-preserving bijection between $V(K) \setminus \{u\}$ and $V(K')$, and likewise between $E(K) \setminus \{\{u,v\}\}$ and $E(K')$. For each edge $e = \{u,w\}$ in $E(K) \setminus \{\{u,v\}\}$, the endpoints of $\overline{e}$ are $\overline{v}$ and $\overline{w}$.
    
    Write $E_u$ for the edges of $K$ incident to $u$. From the previous discussion one easily checks using Proposition \ref{prop:vcdStabs} that \begin{align*}
        \vcd(\Out^T(A)) - \vcd(\Out^{T'}(A)) &= 1 + i(v) + i(u) - z(u) + \sum_{e \in E_u \setminus \{\{u,v\}\} } i(u) - i(\overline{v})\\
        &= 1 - |E_u \setminus \{\{u,v\}\}|,
    \end{align*} where for the second equality we use that $\Stab{T}{u}$ is cyclic; that $\Stab{T}{v}$ is not cyclic since it properly contains $\Stab{T}{v}$, and by Proposition \ref{prop:gammaTree} both of these subgroups are the isomorphic images of parabolic subgroups; and that $\Stab{T}{v} = \Stab{T'}{\overline{v}}$.

    To complete the proof, it remains to argue that $u$ has valence at least 3 in $K$. We first notice that the valence in $K$ is the same as the valence in $T$. This is because every edge incident to $u$ has cyclic stabiliser, but again by Lemma \ref{lem:ZGammaTree} these edges are (the images under an isomorphism of) parabolic subgroups, so cannot cannot be properly contained in the stabiliser of $u$. As such each edge incident to $u$ is in a distinct orbit, so must be in $K$ as it is a strict fundamental domain (here we use strictness to see that $u$ is the only vertex in its orbit in $K$, so any edge of $K$ in the orbit of an edge incident to $u$ must be incident to $u$ itself). It now follows by our assumption that $T$ has no redundant vertices (see Section \ref{sec:deformation}) that $u$ has valence at least 3 in $T$, and hence in $K$.
\end{proof}

It immediately follows that the stabilisers of higher dimensional simplices do not contribute to the VCD.

\begin{lemma}\label{lem:vcdHigherCells}
    Suppose $\Delta$ is a $k$-dimensional simplex in $\mathcal{F_{Z}}$. Then there is an $A$-tree $T$ in $\mathcal{F}_Z$ such that $$\vcd(\Stab{\mathcal{F}_Z}{\Delta}) + k \leq \vcd(\Out^T(A)).$$
\end{lemma}
\begin{proof}
    Take $\Delta$ as in the statement. Then the top vertex of $\Delta$ with respect to the partial order is an $A$-tree which we denote by $T_0$, and $\vcd(\Stab{\mathcal{F}_Z}{\Delta}) \leq \vcd(\Out^{T_0}(A))$ since the action of $\Out(A)$ preserves the partial order so $\Stab{\mathcal{F}_Z}{\Delta} \leq \Out^{T_0}(A)$. By Proposition \ref{prop:sequenceOfProperCollapses}, we may find a sequence of $A$-trees $T_0, \dots T_n$, where $T_n$ is reduced and $T_{i+1}$ is a proper elementary collapse of $T_n$, and $T_n$ is reduced. It must be that $n \geq k$, since $\Delta$ exhibits that $T_0$ admits at least $k$ elementary collapses before reaching a reduced tree, and since reduced trees differ by slide-moves any sequence of elementary collapses to a reduced tree has the same length. By Lemma \ref{lem:vcdUnderProperCollapse}, it follows that $\vcd(\Out^{T_0}(A)) + k \leq \vcd(\Out^{T_k}(A))$, completing the proof.
\end{proof}

In the following theorem, given a defining graph $\Gamma$, we let $c(\Gamma)$ and $bc(\Gamma)$ be the number of chunks and big chunks respectively, as before, and $d(\Gamma)$ be the number of big chunks consisting of a single edge. 

\begin{theorem}\label{thm:vcd}
    Suppose $A_\Gamma$ is a large-type, chunk-rigid, one-ended Artin group, which is not isomorphic to $\mathbb{Z}$ or a dihedral Artin group. Then $$\vcd(\Out(A_\Gamma)) = c(\Gamma) + 2bc(\Gamma) - d(\Gamma) - 3.$$
\end{theorem}
\begin{proof}
    By Theorem \ref{thm:vf} is enough to compute $\cd(\Outc(A_\Gamma))$.

    First we show that $\cd(\Outc(A_\Gamma)) \leq c(\Gamma) + 2bc(\Gamma) - d(\Gamma) - 3$. We will apply Proposition \ref{prop:vcdbrown} to the deformation space $\mathcal{F}_Z$. By Lemma \ref{lem:vcdHigherCells}, we may restrict the supremum in the statement of Proposition \ref{prop:vcdbrown} to the vertices of $\mathcal{F}_Z$. That is, we have $$\cd(\Outc(A_\Gamma)) \leq \sup \{\Outc^T(A) \mid  T \in \mathcal{F}_Z \}.$$

    We now apply Proposition \ref{prop:vcdStabs} to calculate this supremum. By Lemma \ref{lem:vcdUnderProperCollapse}, it is enough to consider reduced trees. It is clear that a reduced $A_\Gamma$-tree $T$ in $\mathcal{F}_Z$ has $bc(\Gamma)$ orbits of vertices with the obvious stabilisers, since this is true for a reduced collapse of $T_{Sp}$ from Definition \ref{def:maxSp} and reduced trees differ by slide moves. Hence such reduced trees have $bc(\Gamma) - 1$ orbits of edges, since the graph of groups is a tree. Clearly big chunk parabolic subgroups are non-cyclic, and they have centre if and only if they are dihedral. Substituting this into the formula from Proposition \ref{prop:vcdStabs}, we see that for any reduced $A$-tree $T$, $$\Outc^T(A) = c(\Gamma) - bc(\Gamma) + 3(bc(\Gamma) - 1) - \sum_{v \in V(K)} z(v) = c(\Gamma) + 2bc(\Gamma) - d(\Gamma) - 3.$$ This establishes the required inequality.

    For the reverse inequality, we will exhibit a free abelian subgroup of $\Outc(A_\Gamma)$ of the required dimension. Indeed, take $T$ to be any reduced $A_\Gamma$ tree in the deformation space $\mathcal{D}_{Sp}$. The number of orbits of vertices in such a tree is $c(A_\Gamma)$, and there are $c(\Gamma) - 1$ orbits of edges since the quotient is a tree. Suppose $u$ and $v$ are vertices of $T$, then there is an edge on the geodeisc between them with stabiliser isomorphic to $\mathbb{Z}$ if and only if $\Stab{A_\Gamma}{u}$ and $\Stab{A_\Gamma}{v}$ are in distinct big chunk parabolic subgroups. It follows that $T$ has $bc(A_\Gamma) - 1$ orbits of edges with stabiliser isomorphic to $\mathbb{Z}$, and hence $c(A_\Gamma) - bc(A_\Gamma)$ orbits of edges with stabiliser isomorphic to a dihedral Artin group. 

    Our free abelian subgroup is now a maximal free abelian subgroup of $\Out^T_{0,+}(A_\Gamma)$, as described by Theorem \ref{thm:twistSubgroup}. Indeed for each orbit of edges with cyclic stabiliser we take 3 Dehn twists, one coming from a generator of such an edge group and one coming from the free direct factor of the centraliser of this element in each of the corresponding vertex groups. For each orbit of edges with dihedral Artin stabiliser we take a Dehn twist coming from the central element. The obvious lifts of these Dehn twists generate a free abelian subgroup of $\Pi_{e \in E} C_{A_{\iota(e)}}(A_e) \times C_{A_{\tau(e)}}(A_e)$ of rank $3(bc(A_\Gamma) - 1) + c(A_\Gamma) - bc(A_\Gamma)$, and the kernel of the map from this subgroup into $\Outc(A)$ is exactly the the $Z(A_v)$ factors of the factor group in Theorem \ref{thm:twistSubgroup}. There are $d(\Gamma)$ such factors, meaning the resultant free abelian subgroup of $\Outc(A)$ has rank $c(\Gamma) + 2bc(\Gamma) - d(\Gamma) - 3$, as required.
\end{proof}

\section{The Tits Alternative}\label{sec:titsAlternative}

In this final section we return to the theme of Section \ref{sec:vabelian}, to an analogue of Theorem \ref{thm:abelianClassification} which applies to subgroups of $\Out(A_\Gamma)$, albeit with a weaker conclusion. This will rely on the deep work of Bestvina, Feighn and Handel, who proved the analogous result for $\Out(F_n)$, and the deformation space $\mathcal{D}_Z$. We begin with a standard definition.

\begin{definition}
    We say that a group $G$ \emph{satisfies the Tits alternative} if every subgroup of $G$ is either virtually solvable, or contains a non-abelian free subgroup. We say that $G$ \emph{satisfies the strong Tits alternative} if every subgroup of $G$ is either abelian, or contains a non-abelian free subgroup.
\end{definition}

It is clear that satisfying the (strong) Tits alternative is a property which passes to subgroups. We recall some other well known facts.

\begin{lemma}\label{lem:raagTits}
    Right-angled Artin groups satisfy the strong Tits alternative.
\end{lemma}
\begin{proof}
    This follows since any two elements of a right-angled Artin group either commute or generate a free subgroup \cite{baudisch1981subgroups}.
\end{proof}

\begin{lemma}\label{lem:titsExtension}
    Suppose $G$ is an extension of $Q$ by $N$, where $Q$ satisfies the Tits alternative and $N$ satisfy the strong Tits alternative. Then $G$ satisfies the Tits alternative.
\end{lemma}
\begin{proof}
    This follows from the fact that abelian-by-virtually solvable groups are virtually solvable, and that extensions of free groups split.
\end{proof}

We will need the fact that, if $F$ is a finitely generated free group, then $\Out(F \times \mathbb{Z})$ satisfies the Tits alternative. This is a consequence of the aforementioned theorem for $\Out(F)$.

\begin{theorem}\cite{bestvina2000tits, bestvina2005tits}\label{thm:outfnTits}
    If $F$ is a finitely generated free group, then $\Out(F)$ satisfies the Tits alternative. 
\end{theorem}

\begin{corollary}\label{cor:ftimeszTits}
    If $F$ is a finitely generated free group, then $\Out(F \times \mathbb{Z})$ satisfies the Tits alternative.
\end{corollary}
\begin{proof}
    First we notice that $\Out(\mathbb{Z}^2) \cong \mathrm{GL}_2(\mathbb{Z})$, which satisfies the Tits alternative by the work of Tits \cite{tits1972free}, whence the Tits alternative gets its name. We henceforth assume that $F$ is non-abelian.

    We observe that the $\mathbb{Z}$ direct factor of $F \times \mathbb{Z}$ constitutes the centre, and the centre is characteristic. Write $\Out_+(F \times \mathbb{Z})$ for the index two subgroup of $\Out(F \times \mathbb{Z})$ which acts trivially on the centre. The Tits alternative passes to finite index overgroups, so it is sufficient to show the result for this subgroup. Since the centre is characteristic, there is a map $\Out_+(F \times \mathbb{Z}) \rightarrow \Out(F)$. Call the kernel of this map $\Out_+^F(F \times \mathbb{Z})$.
    
    Now take $T$ to be the $F \times \mathbb{Z}$-tree obtained by pre-composing a free $F$ action on a tree (for example any action on Cayley graph with respect to a free generating set) with the quotient map $F \times \mathbb{Z} \rightarrow F$. The only elliptic subgroups are subgroups of the centre, which fix $T$ pointwise. One easily checks that $\Out_+^F(F \times \mathbb{Z}) \leq \Out_{0,+}^T(F \times \mathbb{Z})$. However by Theorem \ref{thm:twistSubgroup}, the latter is abelian (notice that here we used that $F$ is non-abelian so that $T$ is not a mapping torus). Hence $\Out_+(F \times \mathbb{Z})$ is an extension of $\Out(F_n)$, which satisfies the Tits alternative by Theorem \ref{thm:outfnTits}, by an abelian group, and so satisfies the Tits alternative by Lemma \ref{lem:titsExtension}.
\end{proof}

\begin{theorem}\label{thm:tits}
    Suppose $A_\Gamma$ is a large-type, chunk-rigid Artin group. The group $\Out(A_\Gamma)$ satisfies the Tits alternative.
\end{theorem}
\begin{proof}
    As in Remark \ref{remark:grushko}, $A_\Gamma$ splits as a free product of large-type, chunk-rigid, one-ended Artin groups and a finitely generated free group. Large-type Artin groups satisfy the Tits alternative \cite{martin2024tits}, so by work of Horbez it is sufficient to show the result for one-end Artin groups \cite{horbez2025tits}.

    If $\Out(A_\Gamma)$ is virtually abelian then the result is obvious, so assume it is not, and hence that $\mathcal{D}_Z$ contains a non-trivial tree. Take $T \in \mathcal{D}_{Z}$ to be an arbitrary $A_\Gamma$-tree. Then apply the tree-of-cylinders construction to $T$, taking commensurability to be the admissible equivalence relation (this works for any $\mathbb{Z}$ splitting of any group; in fact in this case commensurability coincides with equality, since we are dealing with parabolic subgroups). We call the resultant $A_\Gamma$-tree $T_c$. Since $T_c$ is $\Out(A_\Gamma)$ invariant, $\Out(A_\Gamma) = \Out^{T_c}(A_\Gamma)$; we now use the filtration discussed in Section \ref{sec:treepreserve} and drop the $T_c$ superscripts throughout. It is sufficient to prove the result for the finite index subgroup $\Out_0(A_\Gamma)$ which preserves the $A_\Gamma$-orbits in $T_c$. 

    We now consider the map $\rho: \Out_0(A_\Gamma) \rightarrow \Pi_{[v] \in V(T_c/A_\Gamma)} \Out(\Stab{T_c}{v})$. Vertices in $T_c$ are partitioned into $V_0 \cup V_1$. Stabilisers of vertices in $V_0$ are stabilisers of vertices in $T$, and hence are cyclic or big chunk parabolic subgroups of $A_\Gamma$. By Theorem \ref{thm:abelianClassification}, such groups have virtually abelian outer automorphism groups. Vertices in $V_1$ consist of setwise stabilisers of cylinders in $T$. If $Y \subseteq T$ is a cylinder, then there is $S \leq A_\Gamma$ a cyclic parabolic subgroup such that the pointwise stabiliser of any edge in $Y$ is $S$. It follows that $\Stab{T}{Y}$, the setwise stabiliser of $Y$, coincides with the normaliser $N_{A_\Gamma}(S)$. Since no standard generator of an Artin group its conjugate to its inverse (for example by examining the abelianisation), we have $N_{A_\Gamma}(S) = C_{A_\Gamma}(S) \cong F \times \mathbb{Z}$, where the latter isomorphism is by Lemma \ref{lem:centralisers}. Hence, if $v \in V_1$ is a vertex, then $\Out(\Stab{T_c}{v})$ satisfies the Tits alternative by Corollary \ref{cor:ftimeszTits}. Hence the image of $\rho$ is a subgroup of a direct product of groups which satisfy the Tits alternative, so $\mathrm{im}(\rho)$ satisfies the Tits alternative.

    We now turn to $\ker(\rho) = \Out_{0,+}(A_\Gamma)$. By reasoning tantamount to that of Lemma \ref{lem:kerrho}, this is a direct prodcut of free groups. In particular, it is a right-angled Artin group, so satisfies the strong Tits alternative by Lemma \ref{lem:raagTits}. By Lemma \ref{lem:titsExtension}, this completes the proof of the theorem. 
\end{proof}

It is reasonable to ask if the invariant tree of cylinders $T_c$ from the proof of the previous theorem could be used to give a different proof of Theorem \ref{thm:vcd}. We suspect this is indeed possible. The difficulty of such an approach comes down to understanding (the VCD of) the image of the map $\rho$, in particular in the $\Out(F \times \mathbb{Z})$ subgroups.

\bibliographystyle{amsalpha}
\bibliography{bibliography}

\end{document}